\documentclass[reqno]{amsart}
\usepackage{amsmath, amsthm, amssymb, amscd}

\usepackage[a4paper,width=160mm,top=25mm,bottom=25mm,centering]{geometry}

\usepackage{enumitem}
\usepackage{graphicx} % Required for inserting images
\usepackage[dvipsnames]{xcolor}
\usepackage{comment}
\usepackage{cases}
\usepackage{array}
\usepackage{multirow}
\usepackage{longtable}
\usepackage{stmaryrd}
\usepackage{microtype}

\makeatletter
\newsavebox{\@brx}
\newcommand{\llangle}[1][]{\savebox{\@brx}{\(\m@th{#1\langle}\)}%
  \mathopen{\copy\@brx\kern-0.5\wd\@brx\usebox{\@brx}}}
\newcommand{\rrangle}[1][]{\savebox{\@brx}{\(\m@th{#1\rangle}\)}%
  \mathclose{\copy\@brx\kern-0.5\wd\@brx\usebox{\@brx}}}
\makeatother

\usepackage{tikz}
\usepackage{pgf}
\usepackage{tikzscale}
\usepackage{tikz-cd}
\usetikzlibrary{decorations.pathreplacing,decorations.markings}
\usetikzlibrary{arrows, knots, external, positioning}

\makeatletter
\tikzset{column sep/.code=\def\pgfmatrixcolumnsep{\pgf@matrix@xscale*(#1)},
  row sep/.code   =\def\pgfmatrixrowsep{\pgf@matrix@yscale*(#1)},
  matrix xscale/.code=%
    \pgfmathsetmacro\pgf@matrix@xscale{\pgf@matrix@xscale*(#1)},
  matrix yscale/.code=%
    \pgfmathsetmacro\pgf@matrix@yscale{\pgf@matrix@yscale*(#1)},
  matrix scale/.style={/tikz/matrix xscale={#1},/tikz/matrix yscale={#1}}}
\def\pgf@matrix@xscale{1}
\def\pgf@matrix@yscale{1}
\makeatother

\usepackage{url}
\usepackage{caption} % to give a padding between a table and its caption

\newtheorem{theorem}{Theorem}[section]

\newtheorem{lemma}[theorem]{Lemma}
\newtheorem{proposition}[theorem]{Proposition}
\newtheorem{corollary}[theorem]{Corollary}

\theoremstyle{definition}
\newtheorem{definition}[theorem]{Definition}
\newtheorem{remark}[theorem]{Remark}

\numberwithin{equation}{section}

\usepackage[bookmarksnumbered=true, colorlinks=true]{hyperref}
\AtBeginDocument{\hypersetup{citecolor=PineGreen, linkcolor=PineGreen, urlcolor=PineGreen}}

\begin{document}

\title[Fr{\o}yshov invariants]{Fr{\o}yshov invariants in Real Seiberg--Witten Floer theory}

\author{Woohyeok Jo}
\address{HUN-REN R\'enyi Institute of Mathematics, H-1053 Budapest, Re\'altanoda utca 13--15, Hungary}
\email{jo.woohyeok@renyi.hu}

%\thanks{}
\date\today

\begin{abstract}
For a rational homology $3$-sphere with an odd involution, we prove that the sequence of $\operatorname{O}(2)$-equivariant Fr{\o}yshov invariants introduced by Baraglia--Hekmati converges to the Real Fr{\o}yshov invariant introduced by Konno--Miyazawa--Taniguchi. We also show that the Baraglia--Hekmati sequence is a strict refinement by providing an example in which it obstructs the extension of an involution over any smooth integral homology ball, even when both the Real Fr{\o}yshov invariant and the Heegaard Floer correction term vanish.
\end{abstract}

\maketitle

\section{Introduction}

A smooth orientation-preserving involution on a smooth oriented manifold is called an \emph{odd involution} if its fixed-point set is nonempty and has codimension two. Such involutions arise naturally in low-dimensional topology, as they include the deck transformations of double branched covers of $S^3$ along knots, and of $4$-manifolds along smoothly embedded surfaces. Real Seiberg--Witten theory is a variant of Seiberg--Witten theory that provides invariants for $3$- and $4$-manifolds equipped with odd involutions. It has led to a broad range of applications \cite{Tian-Wang-2009, Nakamura-2013, Nakamura-2015, Miyazawa-2023, Baraglia-Hekmati-2024, Konno-Miyazawa-Taniguchi-2024, Konno-Miyazawa-Taniguchi-2025, Kang-Park-Taniguchi-2025, Miyazawa-Park-Taniguchi-2025, Baraglia-2026, Bohm-Montague-2026, Jo-2026, Jo-Tagliente-2026, Kang-Park-Taniguchi-2026}, including the existence of an infinite family of exotic copies of $\mathbb{RP}^2$ in $S^4$ \cite{Miyazawa-2023}, and the non-sliceness of cables of the figure-eight knot \cite{Kang-Park-Taniguchi-2025, Kang-Park-Taniguchi-2026}.

In this paper, we compare two versions of Real Seiberg--Witten Floer cohomology introduced by Konno--Miyazawa--Taniguchi \cite{Konno-Miyazawa-Taniguchi-2024} and Baraglia--Hekmati \cite{Baraglia-Hekmati-2024}. These are defined for a rational homology $3$-sphere $Y$ equipped with an odd involution $\tau$ and a $\operatorname{spin}^c$ structure $\mathfrak{s}$ satisfying $\tau^*\mathfrak{s}\cong \overline{\mathfrak{s}}$. In this setting, the configuration space on which the Chern--Simons--Dirac functional is defined carries an involution $I$. Both approaches follow Manolescu \cite{Manolescu-2003} to construct a Seiberg--Witten Floer spectrum and then take the appropriate equivariant cohomology; see Section \ref{subsec:SWF} for details. The main difference is that Konno--Miyazawa--Taniguchi restrict to \emph{$I$-invariant} configurations, whereas Baraglia--Hekmati carry out the construction \emph{$I$-equivariantly} on the full configuration space. These constructions give rise to Fr{\o}yshov-type invariants: the former produces the \emph{Real Fr{\o}yshov invariant} $\delta_R(Y,\mathfrak{s},\tau)$, while the latter produces an eventually constant sequence $\{\delta_j^{\operatorname{O}(2)}(Y,\mathfrak{s},\tau)\}_{j\geq 0}$ of \emph{$\operatorname{O}(2)$-equivariant Fr{\o}yshov invariants}, whose stable value is denoted by $\delta_\infty^{\operatorname{O}(2)}(Y,\mathfrak{s},\tau)$.\footnote{To avoid confusion, we depart from the original notation of \cite{Baraglia-Hekmati-2024}; see Remark \ref{rmk:notation}.}

It is natural to expect a relation between these invariants. However, as pointed out in \cite[Section 1.3]{Baraglia-Hekmati-2024}, the construction of the Floer spectra involves metric-dependent quantities, which makes a direct comparison between the two theories difficult. The main result of this paper is that the stable value $\delta_\infty^{\operatorname{O}(2)}(Y,\mathfrak{s},\tau)$ of the Baraglia--Hekmati sequence equals twice the Konno--Miyazawa--Taniguchi invariant $\delta_R(Y,\mathfrak{s},\tau)$. 

\begin{theorem}\label{thm:main}
    Let $Y$ be a rational homology $3$-sphere with an odd involution $\tau$, and let $\mathfrak{s}$ be a $\operatorname{spin}^c$ structure on $Y$ such that $\tau^*\mathfrak{s}\cong \overline{\mathfrak{s}}$. Then \[
        \delta^{\operatorname{O}(2)}_\infty(Y,\mathfrak{s},\tau)=2\delta_R(Y,\mathfrak{s},\tau).
    \]
\end{theorem}

Baraglia--Hekmati constructed a spectral sequence relating their Real Seiberg--Witten Floer cohomology to ordinary Seiberg--Witten Floer cohomology \cite[Theorem 3.3]{Baraglia-Hekmati-2024} and used it to show that when $Y$ is an $L$-space, $\delta^{\operatorname{O}(2)}_\infty(Y,\mathfrak{s},\tau)$ equals half of the Heegaard Floer correction term $d(Y,\mathfrak{s})$ \cite[Theorem 1.1(6)]{Baraglia-Hekmati-2024}. Combining this with Theorem \ref{thm:main} gives the following formula for the Real Fr{\o}yshov invariant of an arbitrary $L$-space.

\begin{corollary}
    Let $Y$ be an $L$-space with an odd involution $\tau$, and let $\mathfrak{s}$ be a $\operatorname{spin}^c$ structure on $Y$ such that $\tau^*\mathfrak{s}\cong \overline{\mathfrak{s}}$. Then \[
    \delta_R(Y,\mathfrak{s},\tau)=\frac{1}{4}d(Y,\mathfrak{s}).
    \]
\end{corollary}

Theorem \ref{thm:main} implies that the Baraglia--Hekmati sequence refines the Konno--Miyazawa--Taniguchi invariant. The following proposition shows that the sequence $\{\delta_j^{\operatorname{O}(2)}\}$ can obstruct the extension of an involution over integral homology balls even when both $\delta_R$ and the Heegaard Floer correction term $d$ vanish. Thus, the Baraglia--Hekmati sequence is a \emph{strict} refinement of $\delta_R$, even when restricted to involutions on integral homology spheres that bound smooth integral homology balls.

\begin{proposition}\label{prop:example}
    Put $P:=\Sigma(2,3,11)$ and $Q:=\Sigma(2,7,27)$. Then the equivariant connected sum \[
    (M,\tau):=(P,m)\# (P,m) \# (-Q,m)\# (-P,c)\# (-P,c)\# (Q,c),
    \]
    formed at fixed points, has the following properties. \begin{enumerate}[leftmargin=2em, label=\textup{(\alph*)}]
        \item For the unique spin$^c$ structure, $d(M)=0$, $\delta_R(M,\tau)=0$, and $\delta_0^{\operatorname{O}(2)} (M,\tau)\geq 1$.
        \item $M$ bounds a smooth integral homology ball, but $\tau$ does not extend to a smooth involution on any smooth integral homology ball bounded by $M$.
    \end{enumerate} 
\end{proposition}

Here, $m$ and $c$ are the following involutions on a Seifert fibered integral homology sphere $Y:=\Sigma(a_1,\dots,a_n)$, where $a_1,\dots,a_n\geq 2$ are pairwise coprime. \begin{itemize}[leftmargin=2em]
    \item $m$ is given by the unique order-two element of the Seifert $S^1$-action on $Y$. It is an odd involution precisely when $a_1\cdots a_n$ is even.
    \item $c$ is complex conjugation on $Y$, which is always an odd involution.
\end{itemize}
For the unique $\operatorname{spin}^c$ structure on $Y$, it is proved in \cite[Theorem 4.3]{Baraglia-Hekmati-2024} that when $a_1\cdots a_n$ is even, \begin{equation}\label{eq:delta_for_m}
    \delta_0^{\operatorname{O}(2)}(Y,m)=\frac{d(Y)}{2}, \quad \delta_j^{\operatorname{O}(2)}(Y,m)=-\overline{\mu}(Y) \quad (j\geq 1), \quad \delta^{\operatorname{O}(2)}_j(-Y,m)=\overline{\mu}(Y) \quad (j\geq 0),
\end{equation}
and that, without any parity assumption on $a_1\cdots a_n$, \[
    \delta_j^{\operatorname{O}(2)}(Y,c) \geq -\overline{\mu}(Y), \quad \delta_j^{\operatorname{O}(2)}(-Y,c)\leq \overline{\mu}(Y) \quad (j\geq 0),
\]
where $\overline{\mu}$ is the Neumann--Siebenmann invariant \cite{Neumann-1980, Siebenmann-1980}. We establish the following exact formula for complex conjugation $c$, and use it to prove Proposition \ref{prop:example}.
\begin{theorem}\label{thm:conjugation}
Let $Y=\Sigma(a_1,\dots,a_n)$, where $a_1,\dots,a_n\geq 2$ are pairwise coprime, and let $c$ denote complex conjugation. For the unique spin$^c$ structure on $Y$, \[
    \delta_j^{\operatorname{O}(2)}(Y,c)=-\delta_j^{\operatorname{O}(2)}(-Y,c)=\frac{d(Y)}{2} \quad (j\geq 0).
\]
\end{theorem}

We prove Theorem \ref{thm:conjugation} in Appendix \ref{sec:appendix}, using the $\operatorname{O}(2)$-equivariant lattice spectra developed in \cite{Kang-Park-Taniguchi-2026}. 

\subsection*{Outline of the proof} Here is an outline of the proof of Theorem \ref{thm:main}. We regard $\operatorname{O}(2)$ as the semidirect product $S^1\rtimes \langle I\rangle$, with $I^2=1$ and $Iz=\bar{z}I$ for $z\in S^1$. For simplicity, let us abbreviate $\delta_\infty^{\operatorname{O}(2)}(Y,\mathfrak{s},\tau)$ and $\delta_R(Y,\mathfrak{s},\tau)$ as $\delta_\infty$ and $\delta_R$, respectively. Both invariants can be obtained from a common based $\operatorname{O}(2)$-space $F$ arising as an equivariant Conley index in the construction of the $\operatorname{O}(2)$-equivariant Seiberg--Witten Floer spectrum of $(Y,\mathfrak{s},\tau)$. The space $F$ has two important properties (Lemma \ref{lem:O2_SWF}): \begin{itemize}[leftmargin=2em]
    \item The $S^1$-fixed-point set $F^{S^1}$ is $\operatorname{O}(2)$-homotopy equivalent to a representation sphere. (This reflects the fact that the Seiberg--Witten flow is linear on the reducible configurations.)
    \item $S^1$ acts freely on the complement $F-F^{S^1}$. (This reflects the fact that the $S^1$-action is free on the irreducible configurations.)
\end{itemize}
Following Manolescu's terminology \cite{Manolescu-2016}, we call such a space a space of \emph{type $\operatorname{O}(2)$-SWF}.

To obtain $\delta_\infty$, one takes the $\operatorname{O}(2)$-equivariant Borel cohomology of $F$, which is a graded module over $H^*(\operatorname{BO}(2);\mathbb{F}_2)=\mathbb{F}_2[w_1,w_2]$, where $|w_1|=1$ and $|w_2|=2$. One first localizes this cohomology by inverting $w_2$ and then takes its $w_1$-adic completion. The resulting $w_1$-adic filtration (with a suitable normalization) yields an eventually constant sequence, and $\delta_\infty$ is its stable value. On the other hand, to obtain $\delta_R$, one takes the $I$-fixed-point set $F^I$ of $F$, which has the residual action of $\mathbb{Z}_2=\{\pm 1\}$. Its $\mathbb{Z}_2$-equivariant Borel cohomology is a graded module over $H^*({\operatorname{B}}\mathbb{Z}_2;\mathbb{F}_2)=\mathbb{F}_2[v]$, where $|v|=1$. Modulo $v$-torsion, this cohomology is a free $\mathbb{F}_2[v]$-module of rank one, and $\delta_R$ is the starting degree of this infinite $v$-tower (up to normalization). After taking the grading shifts into account, the proof of Theorem \ref{thm:main} reduces to a statement purely in equivariant algebraic topology concerning spaces of type $\operatorname{O}(2)$-SWF (Proposition \ref{prop:numerical_invariants_comparison}).

To prove Proposition \ref{prop:numerical_invariants_comparison}, the first key step is to reformulate the definition of $\delta_\infty$ in terms of the homomorphism \[
    \widetilde{H}^*_{\operatorname{O}(2)}(F;\mathbb{F}_2) \longrightarrow \widetilde{H}^*_{\operatorname{O}(2)}(F^{S^1};\mathbb{F}_2)
\]
induced by the inclusion of the $S^1$-fixed-point set $F^{S^1}\hookrightarrow F$ (Lemma \ref{lem:numerical_invariants} and Corollary \ref{cor:O(2)_Froyshov}). After inverting $w_1$, the image is generated by a power of $w_2$, whose exponent determines $\delta_\infty$ (Lemma \ref{lem:k_infty}). The second key step is to consider the subgroup \[
    H:=\mathbb{Z}_2\times\langle I\rangle=\{1,-1,I,-I\}\subset\operatorname{O}(2)
\]
and pass to $H$-equivariant cohomology. The homomorphism induced by the inclusion $H\hookrightarrow\operatorname{O}(2)$ is given by (Lemma \ref{lem:restriction_homomorphism}) \[
   H^*(\operatorname{BO}(2);\mathbb{F}_2)= \mathbb{F}_2[w_1,w_2]\longrightarrow H^*({\operatorname{B}}H;\mathbb{F}_2)=\mathbb{F}_2[v,t],  \quad  w_1\mapsto t,\quad w_2\mapsto v(v+t).
\]
We show that passing from $\widetilde{H}^*_{\operatorname{O}(2)}(-;\mathbb{F}_2)$ to $\widetilde{H}^*_{H}(-;\mathbb{F}_2)$ amounts to an extension of scalars along the above homomorphism (Lemma \ref{lem:change_of_groups}). Next, consider the homomorphism on $\widetilde{H}^*_{H}(-;\mathbb{F}_2)$ induced by the inclusion $F^I\hookrightarrow F$. It becomes an isomorphism after inverting $t$ and $v+t$ by the equivariant localization theorem (Lemma \ref{lem:localization}), i.e., \[
\widetilde{H}^*_H(F;\mathbb{F}_2)[t^{-1},(v+t)^{-1}] \xrightarrow{\cong} \widetilde{H}^*_H(F^I;\mathbb{F}_2)[t^{-1},(v+t)^{-1}],
\]
and the target can be related to the $\mathbb{Z}_2$-equivariant cohomology of $F^I$ since $I$ acts trivially on $F^I$. The crucial observation is that, under the composition \[
\mathbb{F}_2[w_1,w_2] \xrightarrow{w_1\mapsto t, \, w_2\mapsto v(v+t)} \mathbb{F}_2[v,t] \xrightarrow{\text{localization}} \mathbb{F}_2[v,t,t^{-1},(v+t)^{-1}],
\]
$w_1$ becomes invertible and $w_2$ becomes a multiple of $v$ by a unit. This allows us to compare the power of $w_2$ determining $\delta_\infty$ with the starting degree of the infinite $v$-tower determining $\delta_R$, thereby completing the proof. 

\subsection*{Acknowledgments} 
The author would like to thank Masaki Taniguchi for suggesting this project, based on his expectation that the Baraglia--Hekmati sequence would converge to the Konno--Miyazawa--Taniguchi invariant. The author was supported by ERC Advanced Grant KnotSurf4d. No AI tools were used in this project.

\section{Seiberg--Witten Floer spectra and \texorpdfstring{Fr{\o}yshov}{Froyshov} invariants}\label{sec:SWF}

We recall the constructions of $\operatorname{O}(2)$-equivariant and Real Seiberg--Witten Floer spectra, and the Fr{\o}yshov-type invariants of Konno--Miyazawa--Taniguchi \cite{Konno-Miyazawa-Taniguchi-2024} and Baraglia--Hekmati \cite{Baraglia-Hekmati-2024}. We also give an equivalent description of the Baraglia--Hekmati invariants.

\subsection{Groups and representations}\label{subsec:representations}

Consider the orthogonal group $\operatorname{O}(2)$. We identify $S^1$ with $\operatorname{SO}(2)$ and view $S^1$ as a subgroup of $\operatorname{O}(2)$. The reflection $I:=\operatorname{diag}(1,-1)\in \operatorname{O}(2)$ satisfies $I^2=1$ and $IzI^{-1}=\bar{z}$ for $z\in S^1$, and we have $\operatorname{O}(2)=S^1\rtimes \langle I \rangle$. We will use the following representations of $\mathbb{Z}_2=\{\pm 1\}$, $S^1$, and $\operatorname{O}(2)$. For $\mathbb{Z}_2$: \begin{itemize}[leftmargin=2em]
    \item $\mathbb{R}$ denotes the trivial real $1$-dimensional representation.
    \item $\widetilde{\mathbb{R}}$ denotes the real $1$-dimensional representation where $-1$ acts by $x\mapsto -x$.
\end{itemize}
For $S^1$: \begin{itemize}[leftmargin=2em]
    \item $\mathbb{R}$ denotes the trivial real $1$-dimensional representation.
    \item $\mathbb{C}$ denotes the real $2$-dimensional representation where $S^1$ acts by scalar multiplication.
\end{itemize}
For $\operatorname{O}(2)$: \begin{itemize}[leftmargin=2em]
    \item $\mathbb{R}$ denotes the trivial real $1$-dimensional representation.
    \item $\widetilde{\mathbb{R}}$ denotes the real $1$-dimensional representation where $S^1$ acts trivially and $I$ acts by $x\mapsto -x$. 
    \item $\mathbb{C}$ denotes the real $2$-dimensional representation where $S^1$ acts by scalar multiplication and $I$ acts by conjugation $z\mapsto \bar{z}$. 
\end{itemize}
Since $I\in \operatorname{O}(2)$ commutes with $-1\in S^1\subset \operatorname{O}(2)$, taking the $I$-fixed-point set of an $\operatorname{O}(2)$-representation yields a representation of $\mathbb{Z}_2=\{ \pm 1\}$. In particular, as $\mathbb{Z}_2$-representations, we have: \begin{equation}\label{eq:I_fixed_points}
    \mathbb{R}^I = \mathbb{R}, \quad \widetilde{\mathbb{R}}^I=0, \quad \mathbb{C}^I=\widetilde{\mathbb{R}}. 
\end{equation}

\subsection{Equivariant stable homotopy categories}\label{subsec:categories}
We introduce the equivariant stable homotopy categories $\mathfrak{C}_G$ for $G\in \{\mathbb{Z}_2,S^1,\operatorname{O}(2)\}$. We work with based $G$-spaces and based $G$-maps, and we assume that the $G$-action fixes the basepoint. Homotopies of based $G$-maps are assumed to be based and $G$-equivariant.  We denote by $[X,Y]_*^G$ the set of homotopy classes of based $G$-maps $X\to Y$. For a finite-dimensional real $G$-representation $V$, we write $S^V:=V\cup \{\infty\}$ for the one-point compactification with basepoint $\infty$, and define $\Sigma^VX:=S^V\wedge X$ for a based $G$-space $X$. 

For $G=\mathbb{Z}_2$, an object of the category $\mathfrak{C}_{\mathbb{Z}_2}$ is a triple $(X,m,n)$, where $X$ is a based $\mathbb{Z}_2$-space having the homotopy type of a based $\mathbb{Z}_2$-CW complex, $m\in \mathbb{Z}$, and $n\in \mathbb{Q}$. We interpret this triple as the formal desuspension $\Sigma^{-m\mathbb{R}-n\widetilde{\mathbb{R}}} X$. For objects $(X,m,n)$ and $(X',m',n')$, if $n-n'\in \mathbb{Z}$, the set of morphisms is defined by \[
\operatorname{Mor}_{\mathfrak{C}_{\mathbb{Z}_2}}((X,m,n),(X',m',n')):=\underset{p,q\to \infty}{\operatorname{colim}} \left[ \Sigma^{p\mathbb R\oplus q\widetilde{\mathbb{R}}}X,\, \Sigma^{(p+m-m')\mathbb{R}\oplus (q+n-n')\widetilde{\mathbb{R}}}X' \right]^{\mathbb{Z}_2}_*.
\]
The morphism set is empty if $n-n'\notin \mathbb{Z}$.

For $G=S^1$, the category $\mathfrak{C}_{S^1}$ is defined in the same way, using the representation $\mathbb{C}$ instead of $\widetilde{\mathbb{R}}$. Thus, an object $(X,m,n)$ in $\mathfrak{C}_{S^1}$ is interpreted as the formal desuspension $\Sigma^{-m\mathbb{R}-n\mathbb{C}}X$.

For $G=\operatorname{O}(2)$, an object of $\mathfrak{C}_{\operatorname{O}(2)}$ is a quadruple $(X,a,b,c)$, where $X$ has the homotopy type of a based $\operatorname{O}(2)$-CW complex, $a,b\in \mathbb{Z}$, and $c\in \mathbb{Q}$. This object is formally interpreted as $\Sigma^{-a\mathbb{R}-b\widetilde{\mathbb{R}}-c\mathbb{C}}X$. When $c-c'\in\mathbb{Z}$, the morphism set is \[
\operatorname{Mor}_{\mathfrak{C}_{\operatorname{O}(2)}} ((X,a,b,c),(X',a',b',c')):=\underset{p,q,r\to \infty}{\operatorname{colim}} \left[\Sigma^{p\mathbb{R}\oplus q\widetilde{\mathbb{R}}\oplus r\mathbb{C}}X,\, \Sigma^{(p+a-a')\mathbb{R}\oplus (q+b-b')\widetilde{\mathbb{R}}\oplus (r+c-c')\mathbb{C}}X' \right]^{\operatorname{O}(2)}_*,
\]
and the morphism set is empty if $c-c'\notin\mathbb{Z}$.

For $G\in \{\mathbb{Z}_2,S^1,\operatorname{O}(2)\}$, an isomorphism in $\mathfrak{C}_G$ is called a \emph{$G$-stable equivalence}, and we write $\simeq_{G,\mathrm{st}}$ for this relation. For any based $\mathbb{Z}_2$-CW complex (resp. $S^1$-CW complex) $X$, we identify it with the object $(X,0,0)$ in $\mathfrak{C}_{\mathbb{Z}_2}$ (resp. $\mathfrak{C}_{S^1}$). Similarly, we identify any based $\operatorname{O}(2)$-CW complex $X$ with the object $(X,0,0,0)$ in $\mathfrak{C}_{\operatorname{O}(2)}$. 

For a $\mathbb{Z}_2$-representation $V$ isomorphic to $\mathbb{R}^p\oplus \widetilde{\mathbb{R}}^q$, we define \[
\Sigma^V (X,m,n):=(\Sigma^VX,m,n), \quad \Sigma^{-V}(X,m,n):=(\Sigma^VX,m+2p, n+2q)
\]
in $\mathfrak{C}_{\mathbb{Z}_2}$. For an $\operatorname{O}(2)$-representation $V$ isomorphic to $\mathbb{R}^p\oplus \widetilde{\mathbb{R}}^q\oplus \mathbb{C}^r$, define \[
\Sigma^V (X,a,b,c):=(\Sigma^VX,a,b,c), \quad \Sigma^{-V}(X,a,b,c):=(\Sigma^V X,a+2p,b+2q,c+2r)
\]
in $\mathfrak{C}_{\operatorname{O}(2)}$. The motivation for these conventions is explained in \cite[Section 3.1]{Dai-Sasahira-Stoffregen-2026}.

For any based $\operatorname{O}(2)$-space $X$, its $I$-fixed-point set $X^I$ has the residual action of $\mathbb{Z}_2=\{ \pm 1\}$, and hence is a based $\mathbb{Z}_2$-space. In view of \eqref{eq:I_fixed_points}, we define a functor $\Phi^I:\mathfrak{C}_{\operatorname{O}(2)}\to \mathfrak{C}_{\mathbb{Z}_2}$ by \begin{equation}\label{eq:mod_2_restriction}
    (X,a,b,c)\longmapsto (X^I,a,c).
\end{equation}

\subsection{Spaces of type SWF and numerical invariants}\label{subsec:type_SWF}
Let $X$ be a based $\mathbb{Z}_2$-space having the homotopy type of a finite based $\mathbb{Z}_2$-CW complex. For a nonnegative integer $s$, we say that $X$ is a space of \emph{type $\mathbb{Z}_2$-$\operatorname{SWF}$ at level} $s$ if the fixed-point set $X^{\mathbb{Z}_2}$ is based $\mathbb{Z}_2$-homotopy equivalent to the sphere $S^{s\mathbb{R}}$. Consider its reduced $\mathbb{Z}_2$-equivariant Borel cohomology $\widetilde{H}^*_{\mathbb{Z}_2}(X;\mathbb{F}_2)$, where we use coefficients in $\mathbb{F}_2=\{0,1\}$. Since \[
\widetilde{H}^*_{\mathbb{Z}_2}(S^0;\mathbb{F}_2)\cong H^*({\operatorname{B}}\mathbb{Z}_2;\mathbb{F}_2)\cong \mathbb{F}_2[v], \quad |v|=1,
\]
$\widetilde{H}^*_{\mathbb{Z}_2}(X;\mathbb{F}_2)$ has a graded $\mathbb{F}_2[v]$-module structure. Also, by the equivariant Thom isomorphism, we have \[
\widetilde{H}^*_{\mathbb{Z}_2} (X^{\mathbb{Z}_2};\mathbb{F}_2)\cong \widetilde{H}^*_{\mathbb{Z}_2}(S^{s\mathbb{R}};\mathbb{F}_2) \cong \mathbb{F}_2[v]\theta , \quad |\theta|=s.
\]

\begin{definition}[{\cite[Section 3.2]{Konno-Miyazawa-Taniguchi-2024}}] We define \[
d(X):=\min\left\{m\geq 0:\text{there exists $x\in \widetilde{H}^m_{\mathbb{Z}_2}(X;\mathbb{F}_2)$ such that $v^kx\neq 0$ for all $k\geq 0$} \right\}.
\]
\end{definition}

The equivariant localization theorem \cite[Theorem III.3.8]{tom_Dieck-1987} implies that the inclusion $X^{\mathbb{Z}_2}\hookrightarrow X$ induces an isomorphism \[
\widetilde{H}^*_{\mathbb{Z}_2}(X;\mathbb{F}_2)[v^{-1}]\xrightarrow{\,\cong\,} \widetilde{H}^*_{\mathbb{Z}_2}(X^{\mathbb{Z}_2};\mathbb{F}_2)[v^{-1}]=\mathbb{F}_2[v,v^{-1}]\theta,
\]
so $d(X)$ is a well-defined finite integer. 

For any finite-dimensional $\mathbb{Z}_2$-representation $V$, the suspension $\Sigma^V X$ is also of type $\mathbb{Z}_2$-SWF, and by the equivariant Thom isomorphism, we have \[
d(\Sigma^V X)=d(X)+\dim_{\mathbb{R}}V.
\]
For an object $(X,m,n)$ in $\mathfrak{C}_{\mathbb{Z}_2}$, where $X$ is of type  $\mathbb{Z}_2$-$\operatorname{SWF}$, we define \begin{equation}\label{eq:spectrum_cohomology}
    \widetilde{H}^*_{\mathbb{Z}_2}((X,m,n);\mathbb{F}_2):= \widetilde{H}^{*+m+n}_{\mathbb{Z}_2}(X;\mathbb{F}_2), \quad d(X,m,n):=d(X)-m-n.
\end{equation}

\vspace{1mm}
Next, let $F$ be a based $\operatorname{O}(2)$-space having the homotopy type of a finite based $\operatorname{O}(2)$-CW complex. For nonnegative integers $a,b$, we say that $F$ is a space of \emph{type $\operatorname{O}(2)$-$\operatorname{SWF}$ at level} $(a,b)$ if \begin{itemize}[leftmargin=2em]
    \item $F^{S^1}$ is based $\operatorname{O}(2)$-homotopy equivalent to the sphere $S^{a\mathbb{R}\oplus b\widetilde{\mathbb{R}}}$.
    \item $S^1$ acts freely on $F-F^{S^1}$. 
\end{itemize}
In this case, we have $F^{\mathbb{Z}_2}=F^{S^1}$ (where $\mathbb{Z}_2=\{ \pm 1\}$), so \[
(F^I)^{\mathbb{Z}_2} = (F^{\mathbb{Z}_2})^{I}=(F^{S^1})^I\simeq_{\mathbb{Z}_2}(S^{a\mathbb{R}\oplus b\widetilde{\mathbb{R}}})^I = S^{a\mathbb{R}},
\]
which shows that $F^I$ is a space of type $\mathbb{Z}_2$-SWF at level $a$. 

We now introduce numerical invariants for spaces of type $\operatorname{O}(2)$-$\operatorname{SWF}$, following \cite[Section 3]{Baraglia-Hekmati-2024}. Since \[
\widetilde{H}^*_{\operatorname{O}(2)}(S^0;\mathbb{F}_2)\cong H^*(\operatorname{BO}(2);\mathbb{F}_2) \cong \mathbb{F}_2[w_1,w_2], \quad |w_1|=1,\,|w_2|=2,
\]
the reduced $\operatorname{O}(2)$-equivariant Borel cohomology $\widetilde{H}^*_{\operatorname{O}(2)}(F;\mathbb{F}_2)$ is a graded module over $\mathbb{F}_2[w_1,w_2]$. Also, by the equivariant Thom isomorphism, we have \begin{equation}\label{eq:equivariant_Thom}
     \widetilde{H}^*_{\operatorname{O}(2)}(F^{S^1};\mathbb{F}_2)\cong \widetilde{H}^*_{\operatorname{O}(2)}(S^{a\mathbb{R}\oplus b\widetilde{\mathbb{R}}};\mathbb{F}_2)     \cong \mathbb{F}_2[w_1,w_2] \theta,  \quad |\theta|=a+b.
\end{equation}
Moreover, by the equivariant localization theorem, the inclusion $\iota:F^{S^1}\hookrightarrow F$ induces an isomorphism \begin{equation}\label{eq:inclusion_isomorphism}
     \iota^*: \widetilde{H}^*_{\operatorname{O}(2)}(F;\mathbb{F}_2)[w_2^{-1}]\xrightarrow{\,\cong\,}\widetilde{H}^*_{\operatorname{O}(2)}(F^{S^1};\mathbb{F}_2)[w_2^{-1}]=\mathbb{F}_2[w_2,w_2^{-1}][w_1]\theta.
\end{equation}

For any graded $\mathbb{F}_2[w_1,w_2]$-module $M$, let $\widehat{M}$ denote the $w_1$-adic completion of the localization $M[w_2^{-1}]$: \[
    \widehat{M}:=  \varprojlim_N \frac{M[w_2^{-1}]}{w_1^N M[w_2^{-1}]},
\]
which is a module over the power-series ring \[
    \mathcal{A}:=\widehat{\mathbb{F}_2[w_1,w_2]} =  \mathbb{F}_2[w_2,w_2^{-1}]\llbracket w_1\rrbracket.
\]
By \eqref{eq:inclusion_isomorphism}, the inclusion $\iota:F^{S^1}\hookrightarrow F$ induces an isomorphism \[
    \widehat{\iota^*}: \widehat{\widetilde{H}^*_{\operatorname{O}(2)}(F;\mathbb{F}_2)} \xrightarrow{\,\cong\,} \widehat{\widetilde{H}^*_{\operatorname{O}(2)}(F^{S^1};\mathbb{F}_2)}= \mathcal{A}\theta,
\]
where the last equality comes from \eqref{eq:equivariant_Thom}. Consider the composition \[
    \rho_F: \widetilde{H}^*_{\operatorname{O}(2)}(F;\mathbb{F}_2) \longrightarrow \widehat{\widetilde{H}^*_{\operatorname{O}(2)}(F;\mathbb{F}_2)} \xrightarrow[\cong]{\widehat{\iota^*}} \mathcal{A}\theta.
\]

\begin{definition}[{\cite[Definition 3.8]{Baraglia-Hekmati-2024}}]
   For each integer $j\geq 0$, we define $d_j(F)$ by \[
 \min\left\{ m\geq 0: \text{there exist $x\in \widetilde{H}^m_{\operatorname{O}(2)}(F;\mathbb{F}_2)$ and $\ell \in \mathbb{Z}$ such that $\rho_F(x)\equiv w_1^jw_2^\ell \theta \pmod{w_1^{j+1} \mathcal{A}\theta}$}\right\}-j.
\] 
\end{definition}

We next provide another description of these numbers. Let $J_F\subset \mathbb{F}_2[w_1,w_2]$ be the homogeneous ideal such that \[
    \operatorname{im}\left(   \iota^*:\widetilde{H}^*_{\operatorname{O}(2)}(F;\mathbb{F}_2)\longrightarrow \widetilde{H}^*_{\operatorname{O}(2)}(F^{S^1};\mathbb{F}_2)=\mathbb{F}_2[w_1,w_2]\theta   \right) =J_F\theta.
\]
\begin{definition}\label{def:k_j}
    For each integer $j\geq 0$, define $k_j(F)$ by \[
    \min\left\{ k\geq0 : \text{there exists homogeneous $f\in J_F$ such that $f\equiv w_1^j w_2^k\pmod{w_1^{j+1}\mathbb{F}_2[w_1,w_2]}$}\right\}.
\]
The isomorphism \eqref{eq:inclusion_isomorphism} implies that $w_2^N\in J_F$ for some $N\geq 0$, so $k_j(F)$ is well-defined with $k_j(F)\leq N$.
\end{definition}

\begin{lemma}\label{lem:numerical_invariants}
For each integer $j\geq 0$, we have \begin{equation}\label{eq:lem:numerical_invariants}
    d_j(F)=a+b+2k_j(F).
\end{equation}
Moreover, the sequence $\{k_j(F)\}_{j\geq 0}$ is nonincreasing and eventually constant.
\end{lemma}
\begin{proof}
We have the following commutative diagram: \[
\begin{tikzcd}[matrix scale=0.4]
&&\widetilde{H}^*_{\operatorname{O}(2)}(F;\mathbb{F}_2) \ar[dd, "\iota^*"] \ar[llddd, bend right=15, twoheadrightarrow] \ar[rrr,PineGreen] &&& {\widetilde{H}^*_{\operatorname{O}(2)}(F;\mathbb{F}_2)[w_2^{-1}]} \ar[rrr, PineGreen] \ar[dd, "\iota^*", "\cong"']  &&& \widehat{\widetilde{H}^*_{\operatorname{O}(2)}(F;\mathbb{F}_2)}  \ar[dd, "\widehat{\iota^*}", "\cong"', PineGreen] \\ \\
&&\widetilde{H}^*_{\operatorname{O}(2)}(F^{S^1};\mathbb{F}_2) \ar[rrr, hook] \ar[d, equal] &&&{\widetilde{H}^*_{\operatorname{O}(2)}(F^{S^1};\mathbb{F}_2)[w_2^{-1}]} \ar[rrr, hook] \ar[d, equal] &&& \widehat{\widetilde{H}^*_{\operatorname{O}(2)}(F^{S^1};\mathbb{F}_2)} \ar[d, equal, PineGreen] \\
J_F\theta \ar[rr, hook] &&{\mathbb{F}_2[w_1,w_2]\theta} \ar[rrr, hook]  &&&{\mathbb{F}_2[w_2,w_2^{-1}][w_1]\theta} \ar[rrr, hook]  &&&{\mathbb{F}_2[w_2,w_2^{-1}]\llbracket w_1\rrbracket\theta=\mathcal{A}\theta}, 
\end{tikzcd}
\]
and $\rho_F$ is the composition of the colored arrows.

To prove \eqref{eq:lem:numerical_invariants}, first suppose $x\in \widetilde{H}^m_{\operatorname{O}(2)}(F;\mathbb{F}_2)$ satisfies \[
    \rho_F(x)\equiv w_1^j w_2^\ell\theta \pmod{w_1^{j+1}\mathcal{A}\theta}
\]
for some $\ell \in \mathbb{Z}$. Let $f\in J_F$ be the element such that $\iota^*x=f\theta$; then $|f|=m-a-b$. Writing $f=\sum_{i\geq 0}f_i(w_2)w_1^i$ with $f_i(w_2)\in \mathbb{F}_2[w_2]$, we must have $f_0=\cdots=f_{j-1}=0$ and $f_j=w_2^\ell$. In particular, we have $\ell\geq0$ and $f-w_1^j w_2^\ell \in w_1^{j+1}\mathbb{F}_2[w_1,w_2]$, which proves that \[
2k_j(F)\leq 2\ell = |f|-j=m-a-b-j.
\]
Taking the minimum over $m$ gives $2k_j(F)\leq d_j(F)-a-b$. Conversely, suppose there exists homogeneous $f\in J_F$ such that $f-w_1^j w_2^k \in w_1^{j+1}\mathbb{F}_2[w_1,w_2]$. Then $|f|=j+2k$, and there exists $x\in \widetilde{H}^{a+b+j+2k}_{\operatorname{O}(2)}(F;\mathbb{F}_2)$ such that $\iota^*x=f\theta$. The above diagram then gives \[
\rho_F(x)=f\theta \equiv w_1^jw_2^k \theta \pmod{w_1^{j+1}\mathcal{A}\theta},
\]
which shows that \[
d_j(F)\leq |x|-j=(a+b+j+2k)-j=a+b+2k,
\]
and taking the minimum over $k$ gives $d_j(F)\leq a+b+2k_j(F)$. This completes the proof of \eqref{eq:lem:numerical_invariants}. 

Finally, it is clear from the definition that $k_{j+1}(F)\leq k_j(F)$. Hence the sequence $\{k_j(F)\}$ is eventually constant, being a nonincreasing sequence of nonnegative integers. 
\end{proof}

We define \[
    k_\infty(F):=\lim_{j\to\infty}k_j(F),\quad d_\infty(F):=\lim_{j\to\infty}d_j(F).
\]
By Lemma \ref{lem:numerical_invariants}, we have \[
    d_\infty(F)=a+b+2k_\infty(F).
\]

If $V$ is a finite-dimensional $\operatorname{O}(2)$-representation isomorphic to $\mathbb{R}^p\oplus  \widetilde{\mathbb{R}}^q\oplus  \mathbb{C}^r$, then $\Sigma^VF$ is of type $\operatorname{O}(2)$-$\operatorname{SWF}$ at level $(a+p,b+q)$, and the equivariant Thom isomorphism gives \[
    d_j(\Sigma^VF)= d_j(F)+\dim_{\mathbb{R}}V \quad (   j=0,1,\dots,\infty).
\]
For an object $(F,\alpha,\beta,\gamma)$ in $\mathfrak{C}_{\operatorname{O}(2)}$, where $F$ is of type $\operatorname{O}(2)$-$\operatorname{SWF}$, we define \begin{align}\label{eq:O2_spectrum_cohomology}
    \begin{split}
        \widetilde{H}^*_{\operatorname{O}(2)}
    ((F,\alpha,\beta,\gamma);\mathbb{F}_2)&:= \widetilde{H}^{*+\alpha+\beta+2\gamma}_{\operatorname{O}(2)} (F;\mathbb{F}_2), \\ d_j(F,\alpha,\beta,\gamma)&:=d_j(F)-\alpha-\beta-2\gamma \quad (j=0,1,\dots,\infty).
    \end{split}
\end{align}

\subsection{O(2)-equivariant and Real Seiberg--Witten Floer spectra}\label{subsec:SWF}

We now recall the construction of the $\operatorname{O}(2)$-equivariant and Real Seiberg--Witten Floer spectra \cite{Baraglia-Hekmati-2024, Konno-Miyazawa-Taniguchi-2024, Kang-Park-Taniguchi-2026}. 

Let $Y$ be a rational homology $3$-sphere with an \emph{odd involution} $\tau$, i.e., an orientation-preserving smooth involution with nonempty fixed-point set of codimension $2$. Let $g$ be a $\tau$-invariant Riemannian metric, and $\mathfrak{s}$ a $\operatorname{spin}^c$ structure such that $\tau^*\mathfrak{s}\cong \overline{\mathfrak{s}}$. Let $\mathbb{S}$ and $\rho:T^*Y\to \operatorname{End}_{\mathbb{C}}(\mathbb{S})$ denote the spinor bundle and Clifford multiplication, respectively. The involution $\tau$ lifts to an anti-linear fiberwise isometry $\mathcal{I}:\mathbb{S}\to\mathbb{S}$ satisfying the following conditions; see \cite[Theorem 2.11]{Konno-Miyazawa-Taniguchi-2024}. \begin{itemize}[leftmargin=2em]
    \item $\mathcal{I}^2=\operatorname{id}_{\mathbb{S}}$.
    \item $\mathcal{I}$ is compatible with Clifford multiplication in the sense that $\mathcal{I}(\rho(a)\phi)=\rho(\tau^*a)\mathcal{I}(\phi)$ for $a\in \Omega^1(Y,\mathbb{R})$ and $\phi\in \Gamma(\mathbb{S})$.
    \item $\mathcal{I}$ is unique up to $\tau$-invariant gauge transformations.
\end{itemize}
Fix an $\mathcal{I}$-compatible reference $\operatorname{spin}^c$ connection $A_0$ whose induced connection on the determinant line bundle is flat, and let $D_{A_0}:\Gamma(\mathbb{S})\to \Gamma(\mathbb{S})$ denote the corresponding Dirac operator. 

Consider the configuration space \[
\mathcal{C}:=\Omega^1(Y,i\mathbb{R})\oplus \Gamma(\mathbb{S}).
\]
The Chern--Simons--Dirac functional $\operatorname{CSD}:\mathcal{C}\to \mathbb{R}$ is defined by \[
\operatorname{CSD}(a,\phi)=-\frac{1}{2}\int_Y a\wedge da +\frac{1}{2}\int_Y \langle \phi, D_{A_0} \phi+\rho(a)\phi\rangle\, {\operatorname{dvol}}.
\]
With respect to the $L^2$-metric, the formal gradient of $\operatorname{CSD}$ is given by \[
\nabla_{L^2}\operatorname{CSD}(a,\phi)=(* da+q(\phi),\, D_{A_0}\phi+\rho(a)\phi),
\]
where $q(\phi):=\rho^{-1}((\phi\otimes \phi^*)_0)\in \Omega^1(Y,i\mathbb{R})$. Here, we are using the $\mathbb{C}$-linear extension $\rho:T^*Y\otimes \mathbb{C}\to \operatorname{End}_{\mathbb{C}}(\mathbb{S})$, which identifies $T^*Y\otimes i\mathbb{R}$ with the bundle of trace-free Hermitian endomorphisms of $\mathbb{S}$. 

The gauge group $\mathcal{G}:=C^\infty(Y,S^1)$ acts on $\mathcal{C}$ by $u\cdot (a,\phi)=(a-u^{-1}du,u\phi)$, and the functional $\operatorname{CSD}$ is gauge invariant. The normalized gauge group $\mathcal{G}_0$ is the subgroup of $\mathcal{G}$ consisting of elements of the form $e^{\xi}$ with $\xi\in C^\infty(Y,i\mathbb{R})$ and $\int_Y \xi\operatorname{dvol}=0$. The global Coulomb slice is given by \[
\mathcal{V}:= \ker d^*\oplus \Gamma(\mathbb{S})\subset \mathcal{C}.
\]
For any $(a,\phi)\in \mathcal{C}$, there exists a unique $u\in \mathcal{G}_0$ such that $u\cdot (a,\phi)\in \mathcal{V}$. The assignment $(a,\phi)\mapsto u\cdot (a,\phi)$ defines a (nonlinear) projection $\Pi:\mathcal{C}\to \mathcal{V}$. For any $(a,\phi)\in \mathcal{V}$, we have \[
d\Pi_{(a,\phi)}\nabla_{L^2}\operatorname{CSD}(a,\phi)=l(a,\phi)+c(a,\phi),
\]
where $l:=*d\oplus D_{A_0}:\mathcal{V}\to \mathcal{V}$ is a linear, $L^2$-self-adjoint operator, and $c:\mathcal{V}\to \mathcal{V}$ is the nonlinear part given by \[
c(a,\phi)=(q(\phi)-d\xi(q(\phi)), \,\rho(a)\phi+\xi(q(\phi))\phi).
\] 
Here $\xi:\Omega^1(Y,i\mathbb{R})\to \Omega^0(Y,i\mathbb{R})$ is the linear operator characterized by \[
d^*d\xi(a)=d^*a, \quad \int_Y \xi(a)\operatorname{dvol}=0 \quad (a\in \Omega^1(Y,i\mathbb{R})). 
\]

The element $I\in\operatorname{O}(2)$ (see Section \ref{subsec:representations}) defines an involution on $\mathcal{C}$ by \[
 I\cdot(a,\phi)=(-\tau^*a,\mathcal{I}\phi).
 \]
Together with the scalar $S^1$-action $z\cdot (a,\phi)=(a,z\phi)$, this gives an action of $\operatorname{O}(2)=S^1\rtimes\langle I\rangle$ on $\mathcal{C}$, which preserves the global Coulomb slice $\mathcal{V}$. The functional $\operatorname{CSD}:\mathcal{C}\to\mathbb{R}$ is $\operatorname{O}(2)$-invariant, and the maps $l,c:\mathcal{V}\to\mathcal{V}$ are $\operatorname{O}(2)$-equivariant. 

For $\lambda,\mu\in \mathbb{R}$ with $\lambda<\mu$, let $\tilde{p}^\mu_\lambda$ denote the $L^2$-orthogonal projection from $\mathcal{V}$ onto the finite-dimensional subspace $\mathcal{V}^\mu_\lambda$ spanned by the eigenvectors of $l$ with eigenvalues in $(\lambda,\mu]$. Choose a smooth function $\beta:\mathbb{R}\to \mathbb{R}$ with $\beta \geq 0$, $\beta^{-1}((0,\infty))=(0,1)$, and $\int_{\mathbb{R}} \beta=1$. Then define $p^\mu_\lambda:\mathcal{V}\to \mathcal{V}$ by \[
p^\mu_\lambda =\int_0^1 \beta(s)\tilde{p}^{\mu-s}_{\lambda+s} \,ds \quad (\mu,-\lambda>1).
\]
Fix an integer $k\geq 4$ and let $\mathcal{V}_{k+1}$ denote the Sobolev completion of $\mathcal{V}$ with respect to the $L^2_{k+1}$-norm. There exists $R>0$ such that, for sufficiently large $\mu$ and $-\lambda$, if $x:\mathbb{R}\to \mathcal{V}^\mu_\lambda$ satisfies \[
\frac{dx}{dt}=-(l+p^\mu_\lambda c)(x(t)), 
\]
and if the image of $x$ is contained in the closed ball $\overline{B}(2R)$ in $\mathcal{V}_{k+1}$ of radius $2R$, then it is in fact contained in the open ball $B(R)$ in $\mathcal{V}_{k+1}$ of radius $R$ \cite[Proposition 3]{Manolescu-2003}.

Let $u:\mathcal{V}^\mu_\lambda \to [0,1]$ be a smooth $\operatorname{O}(2)$-invariant function that vanishes outside $B(3R)\cap \mathcal{V}^\mu_\lambda$ and is identically $1$ on $\overline{B}(2R)\cap \mathcal{V}^\mu_\lambda$. The vector field $x\mapsto -u(x)(l+p^\mu_\lambda c)(x)$ is $\operatorname{O}(2)$-equivariant and compactly supported, so it generates a complete smooth $\operatorname{O}(2)$-equivariant flow $\varphi:\mathbb{R}\times \mathcal{V}^\mu_\lambda\to \mathcal{V}^\mu_\lambda$. The ball $\overline{B}(2R)\cap \mathcal{V}^\mu_\lambda$ is an $\operatorname{O}(2)$-invariant isolating neighborhood of the flow $\varphi$, so there exists an $\operatorname{O}(2)$-equivariant index pair $(N^\mu_\lambda,L^\mu_\lambda)$ for its invariant set. Such a pair can be chosen so that the $\operatorname{O}(2)$-space $N^\mu_\lambda/L^\mu_\lambda$ with basepoint $L^\mu_\lambda/L^\mu_\lambda$ has the homotopy type of a finite $\operatorname{O}(2)$-CW complex. 

The \emph{$\operatorname{O}(2)$-equivariant Seiberg--Witten Floer spectrum} of $(Y,\mathfrak{s},\tau)$ is defined as the object \[
\operatorname{SWF}_{\operatorname{O}(2)}(Y,\mathfrak{s},\tau):= \Sigma^{-\mathcal{V}_\lambda^0} \left(N^\mu_\lambda/L^\mu_\lambda,\,0,\,0,\,n(Y,\mathfrak{s},g)\right)
\]
in $\mathfrak{C}_{\operatorname{O}(2)}$, for sufficiently large $\mu$ and $-\lambda$. The number $n(Y,\mathfrak{s},g)$ is defined in \cite{Manolescu-2003} by \[
n(Y,\mathfrak{s},g):=\operatorname{ind}_{\mathbb{C}}D^+_{X,\mathrm{APS}} - \frac{c_1(\mathfrak{t})^2-\sigma(X)}8 \in\mathbb{Q},
\]
where: \begin{itemize}[leftmargin=2em]
    \item $(X,\mathfrak{t})$ is a compact $\operatorname{spin}^c$ $4$-manifold with boundary $(Y,\mathfrak{s})$, with a Riemannian metric that is isometric to $[0,1]\times Y$ on a boundary collar. 
    \item $\operatorname{ind}_{\mathbb{C}}D_{X,\operatorname{APS}}^+$ is the complex index of the Dirac operator with APS boundary conditions, for a $\operatorname{spin}^c$ connection $\widehat{A}$ on $X$ that is pulled back from the connection $A_0$ on the collar. 
\end{itemize}
The number $n(Y,\mathfrak{s},g)$ is independent of the choice of $X$, and the isomorphism class of $\operatorname{SWF}_{\operatorname{O}(2)}(Y,\mathfrak{s},\tau)$ in $\mathfrak{C}_{\operatorname{O}(2)}$ is an invariant of $(Y,\mathfrak{s},\tau)$. 

If we decompose $\mathcal{V}^0_\lambda$ as \[
 \mathcal{V}_\lambda^0 = V_\lambda^0\oplus W_\lambda^0 \subset \ker d^*\oplus \Gamma(\mathbb{S})=\mathcal{V},
\]
then there exist integers $a_+,a_-,b\geq 0$ such that \[
V_\lambda^0 \cong \mathbb{R}^{a_+}\oplus\widetilde{\mathbb{R}}^{a_-}, \quad W_\lambda^0\cong\mathbb{C}^b
\]
as $\operatorname{O}(2)$-representations, and we have an $\operatorname{O}(2)$-stable equivalence \[
 \operatorname{SWF}_{\operatorname{O}(2)}(Y,\mathfrak{s},\tau)\simeq_{\operatorname{O}(2),\mathrm{st}} \left(N^\mu_\lambda/L^\mu_\lambda,\,a_+,\,a_-,\,b+n(Y,\mathfrak{s},g)\right).
\]

Now recall the functor $\Phi^I:\mathfrak{C}_{\operatorname{O}(2)}\to \mathfrak{C}_{\mathbb{Z}_2}$ given in \eqref{eq:mod_2_restriction}, which takes $I$-fixed-point sets. The \emph{Real Seiberg--Witten Floer spectrum} of $(Y,\mathfrak{s},\tau)$ is defined as the object \[
\operatorname{SWF}_R(Y,\mathfrak{s},\tau):= \Phi^I\operatorname{SWF}_{\operatorname{O}(2)} (Y,\mathfrak{s},\tau)
\]
in $\mathfrak{C}_{\mathbb{Z}_2}$, which is $\mathbb{Z}_2$-stably equivalent to the object \[
\left( (N^\mu_\lambda/L^\mu_\lambda)^I,\,a_+,\,b+n(Y,\mathfrak{s},g)\right).
\]

The following lemma can be proved by the same argument as in the proof of \cite[Lemma 3.13]{Dai-Sasahira-Stoffregen-2026}.
\begin{lemma}\label{lem:O2_SWF}
The space $N^\mu_\lambda/L^\mu_\lambda$ is of type $\operatorname{O}(2)$-$\operatorname{SWF}$ at level $(a_+,a_-)$. Consequently, the space $(N^\mu_\lambda/L^\mu_\lambda)^I$ is of type $\mathbb{Z}_2$-$\operatorname{SWF}$ at level $a_+$.
\end{lemma}

\begin{remark}
    In the above construction of $\operatorname{SWF}_R(Y,\mathfrak{s},\tau)$, we first take the $\operatorname{O}(2)$-equivariant Conley index and then pass to the $I$-fixed-point set. Alternatively, one can first restrict to the $I$-fixed-point set of the configuration space $\mathcal{C}$ and then take the $\mathbb{Z}_2$-equivariant Conley index, which is the original construction in \cite{Konno-Miyazawa-Taniguchi-2024}. As pointed out in \cite[Remark 3.1]{Miyazawa-Park-Taniguchi-2025}, these two constructions are equivalent.
\end{remark}

\subsection{\texorpdfstring{Fr{\o}yshov}{Froyshov} invariants}\label{subsec:Froyshov_invariants}

Let $(Y,\mathfrak{s},\tau)$ be as in Section \ref{subsec:SWF}. We have seen that \begin{align*}
    \operatorname{SWF}_{\operatorname{O}(2)}(Y,\mathfrak{s},\tau)&\simeq_{\operatorname{O}(2),\mathrm{st}} \left(N^\mu_\lambda/L^\mu_\lambda,\,a_+,\,a_-,\,b+n(Y,\mathfrak{s},g)\right), \\
\operatorname{SWF}_R(Y,\mathfrak{s},\tau)&\simeq_{\mathbb{Z}_2,\mathrm{st}} \left((N^\mu_\lambda/L^\mu_\lambda)^I,\,a_+,\,b+n(Y,\mathfrak{s},g)\right).
\end{align*}

\begin{definition}[{\cite[Definitions 3.1, 3.8, 3.11, and 3.14]{Baraglia-Hekmati-2024}}]
    Using \eqref{eq:O2_spectrum_cohomology}, the \emph{$\operatorname{O}(2)$-equivariant Seiberg--Witten Floer cohomology} of $(Y,\mathfrak{s},\tau)$ is defined as the $\mathbb{Q}$-graded $\mathbb{F}_2[w_1,w_2]$-module \[
    \operatorname{SWFH}_{\operatorname{O}(2)}^*(Y,\mathfrak{s},\tau):=\widetilde{H}^*_{\operatorname{O}(2)}(\operatorname{SWF}_{\operatorname{O}(2)}(Y,\mathfrak{s},\tau);\mathbb{F}_2)\cong  \widetilde{H}^{*+a_++a_-+2b+2n(Y,\mathfrak{s},g)}_{\operatorname{O}(2)}(N^\mu_\lambda/L^\mu_\lambda;\mathbb{F}_2),
    \]
    and the \emph{$\operatorname{O}(2)$-equivariant Fr{\o}yshov invariants} of $(Y,\mathfrak{s},\tau)$ are defined by \[
    \delta^{\operatorname{O}(2)}_j(Y,\mathfrak{s},\tau):=\frac{1}{2}d_j(\operatorname{SWF}_{\operatorname{O}(2)}(Y,\mathfrak{s},\tau))=\frac{1}{2}\left(d_j( N^\mu_\lambda/L^\mu_\lambda)-(a_++a_-+2b+2n(Y,\mathfrak{s},g))\right)
    \]
    for $j=0,1,\dots,\infty$. 
\end{definition}

\begin{remark}\label{rmk:notation}
    In \cite{Baraglia-Hekmati-2024}, $ \operatorname{SWFH}_{\operatorname{O}(2)}^*(Y,\mathfrak{s},\tau)$ is denoted by $HSW_R^*(Y,\mathfrak{s},\tau)$, and     $\delta^{\operatorname{O}(2)}_j(Y,\mathfrak{s},\tau)$ is denoted by $\delta^R_j(Y,\mathfrak{s},\tau)$.
\end{remark}

The following corollary, which gives another description of the $\operatorname{O}(2)$-equivariant Fr{\o}yshov invariants, is a direct consequence of Lemma \ref{lem:numerical_invariants}.
\begin{corollary}\label{cor:O(2)_Froyshov}
    For every $j=0,1,\dots,\infty$, we have \[
     \delta^{\operatorname{O}(2)}_j(Y,\mathfrak{s},\tau)=k_j(N^\mu_\lambda/L^\mu_\lambda)-(b+n(Y,\mathfrak{s},g)).
    \]
\end{corollary}

\begin{definition}[{\cite[Definition 3.19]{Konno-Miyazawa-Taniguchi-2024}}]\label{def:Real_Froyshov}
    Using \eqref{eq:spectrum_cohomology}, the \emph{Real Seiberg--Witten Floer cohomology} of $(Y,\mathfrak{s},\tau)$ is defined as the $\mathbb{Q}$-graded $\mathbb{F}_2[v]$-module \[
\operatorname{SWFH}_R^*(Y,\mathfrak{s},\tau) := \widetilde{H}_{\mathbb{Z}_2}^*(\operatorname{SWF}_R(Y,\mathfrak{s},\tau);\mathbb{F}_2)\cong \widetilde{H}^{*+a_++b+n(Y,\mathfrak{s},g)}_{\mathbb{Z}_2}((N^\mu_\lambda/L^\mu_\lambda)^I;\mathbb{F}_2),
\]
and the \emph{Real Fr{\o}yshov invariant} of $(Y,\mathfrak{s},\tau)$ is defined by  \[
\delta_R(Y,\mathfrak{s},\tau) := \frac{1}{2}\,d(\operatorname{SWF}_R(Y,\mathfrak{s},\tau))=\frac{1}{2}\left( d((N^\mu_\lambda/L^\mu_\lambda)^I)-(a_++b+n(Y,\mathfrak{s},g)) \right).
\]
\end{definition}

\section{Proof of Theorem \texorpdfstring{\ref{thm:main}}{1.1}}\label{sec:proof_main}

Theorem \ref{thm:main} is a direct consequence of the following proposition:
\begin{proposition}\label{prop:numerical_invariants_comparison}
    Let $F$ be a space of type $\operatorname{O}(2)$-$\operatorname{SWF}$ at level $(a,b)$. Then we have \[
    k_\infty(F)=d(F^I)-a.
    \]
\end{proposition}

\begin{proof}[Proof of Theorem \textup{\ref{thm:main}}]
    By Corollary \ref{cor:O(2)_Froyshov}, we have \[
     \delta^{\operatorname{O}(2)}_\infty(Y,\mathfrak{s},\tau)=k_\infty(N^\mu_\lambda/L^\mu_\lambda)-(b+n(Y,\mathfrak{s},g)).
    \]
    On the other hand, by Definition \ref{def:Real_Froyshov}, we have \[
    \delta_R(Y,\mathfrak{s},\tau)=\frac{1}{2}\left( d((N^\mu_\lambda/L^\mu_\lambda)^I)-(a_++b+n(Y,\mathfrak{s},g)) \right).
    \]
    Since $N^\mu_\lambda/L^\mu_\lambda$ is a space of type $\operatorname{O}(2)$-$\operatorname{SWF}$ at level $(a_+,a_-)$ by Lemma \ref{lem:O2_SWF}, we have \[
k_\infty(N^\mu_\lambda/L^\mu_\lambda)=d((N^\mu_\lambda/L^\mu_\lambda)^I)-a_+
    \]
    by Proposition \ref{prop:numerical_invariants_comparison}. We conclude that $\delta^{\operatorname{O}(2)}_\infty(Y,\mathfrak{s},\tau)=2 \delta_R(Y,\mathfrak{s},\tau)$. 
\end{proof}

It remains to prove Proposition \ref{prop:numerical_invariants_comparison}; we follow the outline explained in the introduction. Fix a space $F$ of type $\operatorname{O}(2)$-$\operatorname{SWF}$ at level $(a,b)$.
Recall from Section \ref{subsec:type_SWF} that $J_F\subset \mathbb{F}_2[w_1,w_2]$ is the homogeneous ideal such that \[
    \operatorname{im}\left(   \iota^*:\widetilde{H}^*_{\operatorname{O}(2)}(F;\mathbb{F}_2)\longrightarrow \widetilde{H}^*_{\operatorname{O}(2)}(F^{S^1};\mathbb{F}_2)=\mathbb{F}_2[w_1,w_2]\theta   \right) =J_F\theta.
\]
We begin with the following lemma, which provides a characterization of $k_\infty(F)$.
\begin{lemma}\label{lem:k_infty}
    The ideal $J_F \mathbb{F}_2[w_1,w_1^{-1},w_2]$ in $\mathbb{F}_2[w_1,w_1^{-1},w_2]$ is generated by $w_2^{k_\infty(F)}$, i.e., \[
    J_F \mathbb{F}_2[w_1,w_1^{-1},w_2]=w_2^{k_\infty(F)} \mathbb{F}_2[w_1,w_1^{-1},w_2]  \subset \mathbb{F}_2[w_1,w_1^{-1},w_2].
    \]
\end{lemma}
\begin{proof} Put $R:=\mathbb{F}_2[w_1,w_1^{-1},w_2]$ and $z:=w_2/w_1^2$. Then $|z|=0$ and $R=\mathbb{F}_2[w_1,w_1^{-1},z]=\mathbb{F}_2[z][w_1,w_1^{-1}]$. The ideal $J_F R\subset R$ is homogeneous, and it is generated by its degree-zero part $(J_FR)^0\subset \mathbb{F}_2[z]$. Since $\mathbb{F}_2[z]$ is a PID, we can choose a monic generator $f(z)\in \mathbb{F}_2[z]$ of the ideal $(J_FR)^0$.

We have seen in Definition \ref{def:k_j} that $w_2^N\in J_F$ for some $N\geq 0$. Thus, $z^N=w_1^{-2N}w_2^N\in (J_FR)^0$, so $f(z)$ must divide $z^N$, which implies that $f(z)=z^k$ for some $0\leq k\leq N$. It follows that $J_FR = z^k R=w_2^kR$, and therefore \[
J_F \subset \mathbb{F}_2[w_1,w_2]\cap w_2^k R = w_2^k\mathbb{F}_2[w_1,w_2],
\]
which shows that every element of $J_F$ is a multiple of $w_2^k$. Hence $k_j(F)\geq k$ for every $j\geq 0$. On the other hand, since $w_2^k\in J_FR$, we have $w_1^Mw_2^k\in J_F$ for some $M\geq 0$, which shows that $k_j(F)\leq k$ for every $j\geq M$. We conclude that $k_\infty(F)=k$.
\end{proof}

Next, consider the universal principal $\operatorname{O}(2)$-bundle $\operatorname{EO}(2)\to \operatorname{BO}(2)$. For any closed subgroup $K\subset \operatorname{O}(2)$, the projection $\operatorname{EO}(2)\to \operatorname{EO}(2)/K$ is a universal principal $K$-bundle. We use the identification ${\operatorname{E}}K=\operatorname{EO}(2)$ and ${\operatorname{B}}K=\operatorname{EO}(2)/K$. We now focus on the subgroup \[
H:=\mathbb{Z}_2\times \langle I\rangle=\{1,-1,I,-I\}\subset \operatorname{O}(2).
\]
Note that \begin{equation}\label{eq:cohomology_BH}
   H^*({\operatorname{B}}H;\mathbb{F}_2) \cong H^*({\operatorname{B}}\mathbb{Z}_2;\mathbb{F}_2)\otimes H^*({\operatorname{B}}\langle I\rangle;\mathbb{F}_2) \cong \mathbb{F}_2[v,t], 
\end{equation}
with $v\in H^1({\operatorname{B}}\mathbb{Z}_2;\mathbb{F}_2)$ and $t\in H^1({\operatorname{B}}\langle I\rangle;\mathbb{F}_2)$. 

\begin{lemma}\label{lem:restriction_homomorphism}
    The homomorphism \[
    H^*(\operatorname{BO}(2);\mathbb{F}_2)\cong \mathbb{F}_2[w_1,w_2]\longrightarrow H^*({\operatorname{B}}H;\mathbb{F}_2) \cong \mathbb{F}_2[v,t]
    \]
    induced by the map ${\operatorname{B}}H\to \operatorname{BO}(2)$ is given by $w_1\mapsto t$, $w_2\mapsto v(v+t)$. 
\end{lemma}
\begin{proof}
    Recall the $\operatorname{O}(2)$-representation $\mathbb{C}$ from Section \ref{subsec:representations}, and consider the associated vector bundle \begin{equation}\label{eq:universal_2_plane_bundle}
        \operatorname{EO}(2)\times_{\operatorname{O}(2)}\mathbb{C} \longrightarrow \operatorname{BO}(2),
    \end{equation}
which is the universal (real) $2$-plane bundle. It is a standard fact that its first and second Stiefel--Whitney classes freely generate $H^*(\operatorname{BO}(2);\mathbb{F}_2)$ as a polynomial algebra over $\mathbb{F}_2$, i.e., we have \[
H^*(\operatorname{BO}(2);\mathbb{F}_2) \cong \mathbb{F}_2[w_1,w_2], \quad w_1=w_1(\operatorname{EO}(2)\times_{\operatorname{O}(2)}\mathbb{C} ), \quad w_2=w_2(\operatorname{EO}(2)\times_{\operatorname{O}(2)}\mathbb{C}).
\]
Similarly, for the $\mathbb{Z}_2$-representation $\widetilde{\mathbb{R}}$, we have \[
H^*({\operatorname{B}}\mathbb{Z}_2;\mathbb{F}_2)\cong \mathbb{F}_2[v], \quad v=w_1({\operatorname{E}}\mathbb{Z}_2 \times _{\mathbb{Z}_2}\widetilde{\mathbb{R}}).
\]

Now, consider the restriction of the $\operatorname{O}(2)$-representation $\mathbb{C}$ to the subgroup $H$. As $H$-representations, we have $\mathbb{C}=\mathbb{R}\oplus i\mathbb{R}$, where: \begin{itemize}[leftmargin=2em]
    \item On $\mathbb{R}$, $-1\in \mathbb{Z}_2$ acts by $-\operatorname{id}$ and $I$ acts trivially.
    \item On $i\mathbb{R}$, both $-1$ and $I$ act by $-\operatorname{id}$.
\end{itemize}
Therefore, we have \[
(1+w_1+w_2)|_{{\operatorname{B}}H} = (1+w_1({\operatorname{E}}H\times _H \mathbb{R}))\cdot (1+w_1({\operatorname{E}}H\times _H i\mathbb{R})) = (1+v)(1+v+t),
\]
which proves the result. 
\end{proof}

Using the homomorphism of Lemma \ref{lem:restriction_homomorphism}, we may view $\mathbb{F}_2[v,t]$ as an $\mathbb{F}_2[w_1,w_2]$-algebra. It is easy to see that \[
    \mathbb{F}_2[v,t]\cong \frac{\mathbb{F}_2[w_1,w_2][v]}{(v^2+w_1v+w_2)}
\]
as $\mathbb{F}_2[w_1,w_2]$-algebras. In particular, $\mathbb{F}_2[v,t]$ is a free $\mathbb{F}_2[w_1,w_2]$-module of rank $2$ with basis $\{1,v\}$. 

For any based $\operatorname{O}(2)$-space $X$, let \[
r_X:\widetilde{H}^*_{\operatorname{O}(2)}(X;\mathbb{F}_2)\longrightarrow \widetilde{H}^*_H(X;\mathbb{F}_2)
\]
denote the change-of-group homomorphism, induced by the map of pairs \[
({\operatorname{E}}H\times_H X, {\operatorname{B}}H)\longrightarrow (\operatorname{EO}(2)\times_{\operatorname{O}(2)}X, \operatorname{BO}(2)).
\]

\begin{lemma}\label{lem:change_of_groups}
    Let $X$ be a based $\operatorname{O}(2)$-space having the homotopy type of a finite based $\operatorname{O}(2)$-CW complex. Then we have a natural isomorphism   \[
        \widetilde{H}^*_{\operatorname{O}(2)}(X;\mathbb{F}_2)\otimes_{\mathbb{F}_2[w_1,w_2]} \mathbb{F}_2[v,t] \longrightarrow \widetilde{H}^*_H(X;\mathbb{F}_2)
    \]
    of graded $\mathbb{F}_2[v,t]$-modules given by $\alpha\otimes p\mapsto p \cdot r_X(\alpha)$.
\end{lemma}
\begin{proof}
Observe that $\operatorname{O}(2)/H\cong S^1/\mathbb{Z}_2=\mathbb{RP}^1$. Thus, the projectivization of the universal $2$-plane bundle \eqref{eq:universal_2_plane_bundle} is \[
\operatorname{EO}(2)\times_{\operatorname{O}(2)}\mathbb{RP}^1 \cong \operatorname{EO}(2)\times_{\operatorname{O}(2)}(\operatorname{O}(2)/H) \cong \frac{\operatorname{EO}(2)}{H}={\operatorname{B}}H.
\]
These homeomorphisms commute with the projections onto $\operatorname{BO}(2)$. Therefore, the map ${\operatorname{B}}H\to \operatorname{BO}(2)$ is isomorphic to the projectivization of \eqref{eq:universal_2_plane_bundle}. Then from the pullback square \[
\begin{tikzcd}
    {\operatorname{E}}H\times_H X \ar[d] \ar[r] & {\operatorname{B}}H \ar[d] \\ \operatorname{EO}(2)\times_{\operatorname{O}(2)}X \ar[r] & \operatorname{BO}(2),
\end{tikzcd}
\]
we see that the map ${\operatorname{E}}H\times_H X \to \operatorname{EO}(2)\times_{\operatorname{O}(2)}X$ is the pullback of the $\mathbb{RP}^1$-bundle $\operatorname{EO}(2)\times_{\operatorname{O}(2)}\mathbb{RP}^1\to \operatorname{BO}(2)$. 

If $\mathbb{R}$ denotes the $H$-representation where $-1$ acts by $-\operatorname{id}$ and $I$ acts trivially, then the first Stiefel--Whitney class of the bundle ${\operatorname{E}}H\times_H \mathbb{R} \to {\operatorname{B}}H$ is the class $v$, as in the proof of Lemma \ref{lem:restriction_homomorphism}. Moreover, the restriction of this bundle to each $\mathbb{RP}^1$ fiber of ${\operatorname{B}}H\to \operatorname{BO}(2)$ is the tautological line bundle. It follows that $\{1,v\}$ restricts to a basis of $H^*(\mathbb{RP}^1;\mathbb{F}_2)$ over $\mathbb{F}_2$ for each fiber. Therefore, the Leray--Hirsch theorem gives a natural isomorphism  \[
        H^*(\operatorname{EO}(2)\times_{\operatorname{O}(2)}X;\mathbb{F}_2) \otimes_{\mathbb{F}_2[w_1,w_2]}\mathbb{F}_2[v,t] \xrightarrow{\cong } H^*( {\operatorname{E}}H\times_H X;\mathbb{F}_2)
    \]
of $\mathbb{F}_2[v,t]$-modules. Now applying the five lemma to the commutative diagram {\footnotesize
\[
\begin{tikzcd}
 0 \ar[r] & \widetilde{H}^*_{\operatorname{O}(2)}(X;\mathbb{F}_2)\otimes{\mathbb{F}_2[v,t]} \ar[d] \ar[r] &   {H^*(\operatorname{EO}(2)\times_{\operatorname{O}(2)}X;\mathbb{F}_2) \otimes\mathbb{F}_2[v,t]} \ar[d, "\cong"] \ar[r] & H^*(\operatorname{BO}(2);\mathbb{F}_2) \otimes{\mathbb{F}_2[v,t]} \ar[d, "\cong"] \ar[r] & 0 \\
 0 \ar[r] & \widetilde{H}^*_H(X;\mathbb{F}_2) \ar[r] & H^*({\operatorname{E}}H\times_H X;\mathbb{F}_2) \ar[r] & H^*({\operatorname{B}}H;\mathbb{F}_2) \ar[r] & 0 
\end{tikzcd}
\]}
gives the result. (The tensor products in the diagram are taken over $\mathbb{F}_2[w_1,w_2]$.)
\end{proof}

Applying Lemma \ref{lem:change_of_groups} to the inclusion $F^{S^1}\hookrightarrow F$ gives a commutative diagram \[
\begin{tikzcd}
    \widetilde{H}^*_{\operatorname{O}(2)}(F;\mathbb{F}_2)\otimes_{\mathbb{F}_2[w_1,w_2]}{\mathbb{F}_2[v,t]} \ar[d, "\cong"] \ar[r] & \widetilde{H}^*_{\operatorname{O}(2)}(F^{S^1};\mathbb{F}_2)\otimes_{\mathbb{F}_2[w_1,w_2]}{\mathbb{F}_2[v,t]} \ar[d, "\cong"] \\
    \widetilde{H}^*_H(F;\mathbb{F}_2) \ar[r] & \widetilde{H}^*_H(F^{S^1};\mathbb{F}_2).
\end{tikzcd}
\]
Recall from \eqref{eq:equivariant_Thom} that $\widetilde{H}^*_{\operatorname{O}(2)}(F^{S^1};\mathbb{F}_2)=\mathbb{F}_2[w_1,w_2]\theta$ with $|\theta|=a+b$. Similarly, we have \begin{equation}\label{eq:equivariant_Thom_H}
    \widetilde{H}^*_H(F^{S^1};\mathbb{F}_2)=\mathbb{F}_2[v,t]\theta', \quad |\theta'|=a+b,
\end{equation}
where $\theta\mapsto \theta'$ under $\widetilde{H}^*_{\operatorname{O}(2)}(F^{S^1};\mathbb{F}_2)\to \widetilde{H}^*_H(F^{S^1};\mathbb{F}_2)$. Since the image of $\widetilde{H}^*_{\operatorname{O}(2)}(F;\mathbb{F}_2)\to \widetilde{H}^*_{\operatorname{O}(2)}(F^{S^1};\mathbb{F}_2)$ is $J_F\theta$, the diagram above shows that \begin{equation}\label{eq:H_image_ideal}
    \operatorname{im}\left(\widetilde{H}_H^*(F;\mathbb{F}_2)\longrightarrow  \widetilde{H}_H^*(F^{S^1};\mathbb{F}_2)\right)=J_F\mathbb{F}_2[v,t]\theta'.
\end{equation}

Now consider the localization \[
    \Lambda:=\mathbb{F}_2[v,t][(t(v+t))^{-1}]= \mathbb{F}_2[v,t,t^{-1},(v+t)^{-1}],
\]
inverting $t$ and $v+t$.

\begin{lemma}\label{lem:localization}
    The inclusion $F^I\hookrightarrow F$ induces an isomorphism \[
        \widetilde{H}_H^*(F;\mathbb{F}_2) \otimes_{\mathbb{F}_2[v,t]}\Lambda \xrightarrow{\cong} \widetilde{H}_H^*(F^I;\mathbb{F}_2) \otimes_{\mathbb{F}_2[v,t]}\Lambda
    \]
    of $\Lambda$-modules.
\end{lemma}
\begin{proof}
 For any point $x\in F-F^I$, its stabilizer in $H$ is $\{1\}$, $\mathbb{Z}_2=\{\pm1\}$, or $\langle -I\rangle$. The image of the class $t(v+t)\in \mathbb{F}_2[v,t]=H^*({\operatorname{B}}H;\mathbb{F}_2)$ is zero in both $H^*({\operatorname{B}}\mathbb{Z}_2;\mathbb{F}_2)$ and $H^*({\operatorname{B}}\langle-I\rangle;\mathbb{F}_2)$. Therefore, the equivariant localization theorem \cite[Theorem III.3.8]{tom_Dieck-1987} gives an isomorphism \[
  \widetilde{H}_H^*(F;\mathbb{F}_2)[(t(v+t))^{-1}]\xrightarrow{\cong} \widetilde{H}_H^*(F^I;\mathbb{F}_2) [(t(v+t))^{-1}],
 \] 
which proves the result. 
\end{proof}

Now we are ready to prove Proposition \ref{prop:numerical_invariants_comparison}.

\begin{proof}[Proof of Proposition \textup{\ref{prop:numerical_invariants_comparison}}]
We have seen in Section \ref{subsec:type_SWF} that $F^H=(F^I)^{\mathbb{Z}_2}$ is homotopy equivalent to $S^{a\mathbb{R}}$. Thus, the equivariant Thom isomorphism gives \[
    \widetilde{H}_{\mathbb{Z}_2}^*(F^H;\mathbb{F}_2)=\mathbb{F}_2[v]\theta_{\mathbb{Z}_2}, \quad \widetilde{H}_H^*(F^H;\mathbb{F}_2)  \cong \mathbb{F}_2[v,t] \theta_H, \quad |\theta_{\mathbb{Z}_2}|=|\theta_H|=a,
\]
and $\theta_H\mapsto \theta_{\mathbb{Z}_2}$ under $\widetilde{H}^*_H(F^H;\mathbb{F}_2)\to \widetilde{H}^*_{\mathbb{Z}_2}(F^H;\mathbb{F}_2)$. By the equivariant localization theorem, the inclusion $F^H\hookrightarrow F^I$ induces an isomorphism \[
\widetilde{H}_{\mathbb{Z}_2}^*(F^I;\mathbb{F}_2)[v^{-1}]\xrightarrow{\cong} \widetilde{H}^*_{\mathbb{Z}_2}(F^H;\mathbb{F}_2)[v^{-1}].
\]
Therefore, there exists $\ell\geq 0$ such that \[
\operatorname{im}\left( \rho:\widetilde{H}_{\mathbb{Z}_2}^*(F^I;\mathbb{F}_2)\longrightarrow  \widetilde{H}^*_{\mathbb{Z}_2}(F^H;\mathbb{F}_2)\right)=v^\ell\mathbb{F}_2[v]\theta_{\mathbb{Z}_2}.
\]
Moreover, $\ker\rho$ consists precisely of the $v$-torsion classes. Thus, a homogeneous class in $\widetilde{H}_{\mathbb{Z}_2}^*(F^I;\mathbb{F}_2)$ is $v$-nontorsion if and only if its image under $\rho$ is nonzero. By the definition of $d(F^I)$, we obtain \begin{equation}\label{eq:d_F_I}
    d(F^I)=a+\ell.
\end{equation}

Recall from \eqref{eq:cohomology_BH} that $H^*({\operatorname{B}}\langle I\rangle;\mathbb{F}_2)\cong \mathbb{F}_2[t]$. Since $\langle I\rangle$ acts trivially on $F^I$, we have ${\operatorname{E}}H\times_H F^I\simeq  ({\operatorname{E}}\mathbb{Z}_2\times_{\mathbb{Z}_2} F^I)\times {\operatorname{B}}\langle I\rangle$, and similarly for $F^H$. Therefore, we have a commutative diagram \[
\begin{tikzcd}
\widetilde{H}^*_{\mathbb{Z}_2}(F^I;\mathbb{F}_2)\otimes_{\mathbb{F}_2}{\mathbb{F}_2[t]} \ar[d,"\cong"] \ar[r, "\rho\otimes \operatorname{id}"] & \widetilde{H}^*_{\mathbb{Z}_2}(F^H;\mathbb{F}_2)\otimes_{\mathbb{F}_2}{\mathbb{F}_2[t]} \ar[d,"\cong"] \\
\widetilde{H}^*_H(F^I;\mathbb{F}_2) \ar[r] & \widetilde{H}^*_H(F^H;\mathbb{F}_2),
\end{tikzcd}
\]
where the vertical maps are isomorphisms by the K\"unneth theorem. It follows that \begin{equation}\label{eq:rho}
    \operatorname{im}\left(\widetilde{H}_H^*(F^I;\mathbb{F}_2)\longrightarrow\widetilde{H}_H^*(F^H;\mathbb{F}_2) \right)= v^{\ell}\mathbb{F}_2[v,t]\theta_H.
\end{equation}

On the other hand, since $F^{S^1}\simeq_H S^{a\mathbb{R}\oplus b\widetilde{\mathbb{R}}}$, the inclusion $F^H\hookrightarrow F^{\mathbb{Z}_2}=F^{S^1}$ can be identified with the inclusion $S^{a\mathbb{R}}\hookrightarrow S^{a\mathbb{R}\oplus b\widetilde{\mathbb{R}}}$. Recall from \eqref{eq:equivariant_Thom_H} that $\widetilde{H}^*_H(F^{S^1};\mathbb{F}_2)=\mathbb{F}_2[v,t]\theta'$ with $|\theta'|=a+b$. It follows that $\theta'\mapsto t^b\theta_H$ under the map \[
    \widetilde{H}_H^*(F^{S^1};\mathbb{F}_2)=\mathbb{F}_2[v,t]\theta' \longrightarrow     \widetilde{H}_H^*(F^H;\mathbb{F}_2)=\mathbb{F}_2[v,t]\theta_H.
\]

Now consider the following diagram of inclusions: \[
\begin{tikzcd}
    F & F^{S^1} \ar[l, hook'] \\ F^I \ar[u, hook] & F^H. \ar[u, hook] \ar[l, hook']
\end{tikzcd}
\]
Taking $\widetilde{H}^*_H(-;\mathbb{F}_2) \otimes_{\mathbb{F}_2[v,t]} \Lambda$ gives a commutative diagram \[
\begin{tikzcd}
\widetilde{H}^*_H(F;\mathbb{F}_2)\otimes_{\mathbb{F}_2[v,t]}\Lambda   \ar[r] \ar[d, "\cong"] & \widetilde{H}^*_H(F^{S^1};\mathbb{F}_2)\otimes_{\mathbb{F}_2[v,t]} \Lambda = \Lambda\theta'  \ar[d, "\theta'\mapsto t^b\theta_H"] \\
\widetilde{H}_H^*(F^I;\mathbb{F}_2) \otimes_{\mathbb{F}_2[v,t]}\Lambda \ar[r] &  \widetilde{H}_H^*(F^H;\mathbb{F}_2) \otimes_{\mathbb{F}_2[v,t]}\Lambda=\Lambda\theta_H.
\end{tikzcd}
\]
The left vertical map is an isomorphism by Lemma \ref{lem:localization}. The image of the upper horizontal map is $J_F\Lambda\theta'$ by \eqref{eq:H_image_ideal}, and the image of the lower horizontal map is $v^\ell\Lambda\theta_H$ by \eqref{eq:rho}. We have seen above that the right vertical map sends $\theta'\mapsto t^b\theta_H$. It follows from commutativity that \[
    v^\ell\Lambda\theta_H=   t^bJ_F\Lambda\theta_H.
\]
Since $t$ is invertible in $\Lambda=\mathbb{F}_2[v,t,t^{-1},(v+t)^{-1}]$, we obtain \begin{equation}\label{eq:v_ell}
    v^\ell\Lambda=J_F\Lambda.
\end{equation}

Recall from Lemma \ref{lem:k_infty} that \[
J_F \mathbb{F}_2[w_1,w_1^{-1},w_2]=w_2^{k_\infty(F)} \mathbb{F}_2[w_1,w_1^{-1},w_2]  \subset \mathbb{F}_2[w_1,w_1^{-1},w_2].
\]
On the other hand, the homomorphism $\mathbb{F}_2[w_1,w_2]\to \mathbb{F}_2[v,t]$ of Lemma \ref{lem:restriction_homomorphism}, given by $w_1\mapsto t$ and $w_2\mapsto v(v+t)$, extends to a homomorphism \[
\mathbb{F}_2[w_1,w_1^{-1},w_2]\longrightarrow \mathbb{F}_2[v,t,t^{-1},(v+t)^{-1}]=\Lambda.
\]
It follows that \begin{equation}\label{eq:v_k_infty}
   J_F\Lambda = (v(v+t))^{k_\infty(F)}  \Lambda = v^{k_\infty(F)}\Lambda,  
\end{equation}
where the last equality uses the fact that $v+t$ is invertible in $\Lambda$. Combining \eqref{eq:v_ell} and \eqref{eq:v_k_infty} shows that \[
    v^\ell\Lambda=v^{k_\infty(F)}\Lambda.
\]
Since $\Lambda$ is an integral domain and $v$ is not a unit in $\Lambda$, we must have $\ell= k_\infty(F)$. Recalling $d(F^I)=a+\ell$ from \eqref{eq:d_F_I}, we conclude that $k_\infty(F)=d(F^I)-a$, as desired. 
\end{proof}

\section{Proof of Proposition \texorpdfstring{\ref{prop:example}}{1.3}}\label{sec:example}

Recall that $P=\Sigma(2,3,11)$, $Q=\Sigma(2,7,27)$, and \[
    (M,\tau)=(P,m)\#(P,m)\#(-Q,m)\#(-P,c)\#(-P,c)\#(Q,c).
\]
For simplicity, we abbreviate $\delta_j^{\operatorname{O}(2)}$ to $\delta_j$ for $j=0,1,\dots,\infty$. We will use the following properties of $\delta_j$: \begin{enumerate}[leftmargin=2em, label=(\arabic*)]
    \item \label{item_1} \cite[Proposition 3.9]{Baraglia-Hekmati-2024} $\delta_j(Y,\mathfrak{s},\tau)\equiv d(Y,\mathfrak{s})/2 \pmod{\mathbb{Z}}$. In particular, $\delta_j(Y,\mathfrak{s},\tau)$ is an integer if $Y$ is an integral homology sphere. 
    \item \label{item_2} \cite[Proposition 3.13]{Baraglia-Hekmati-2024} $\delta_i(Y,\mathfrak{s},\tau)+\delta_j(-Y,\mathfrak{s},\tau) \geq 0$ for all $i,j\geq 0$. 
    \item \label{item_3} \cite[Proposition 3.15]{Baraglia-Hekmati-2024} For an equivariant connected sum, \[
    \delta_{i+j}(Y_1\#Y_2,\mathfrak{s}_1\#\mathfrak{s}_2,\tau_1\#\tau_2) \leq \delta_i(Y_1,\mathfrak{s}_1,\tau_1) +\delta_j(Y_2,\mathfrak{s}_2,\tau_2) \quad (i,j\geq 0).
    \]
    \item \label{item_4} \cite[Proposition 3.16]{Baraglia-Hekmati-2024} If $\ell (Y,\mathfrak{s})\in \mathbb{Q}$ denotes the lowest grading in which $\operatorname{HF}^+(Y,\mathfrak{s})$ is nonzero, then \[
    \frac{\ell(Y,\mathfrak{s})-j}{2} \leq \delta_j(Y,\mathfrak{s},\tau).
    \]
    \item \label{item_5} \cite[Theorem 3.17, Remarks 3.18 and 3.19]{Baraglia-Hekmati-2024} Each $\delta_j$ is an equivariant rational homology cobordism invariant. In particular, $\delta_j(Y,\mathfrak{s},\tau)=0$ for every $j$ if $(Y,\mathfrak{s},\tau)$ bounds an equivariant rational homology ball. 
\end{enumerate}

\begin{proof}[Proof of Proposition \textup{\ref{prop:example}}]
Since we will only consider integral homology spheres, we omit the unique $\operatorname{spin}^c$ structures from the notation. Note that $M\cong Z\#(-Z)$, where $Z=P\#P\#(-Q)$. Thus, $M$ bounds the smooth integral homology ball $(Z-\operatorname{int}B^3)\times [0,1]$. In particular, $d(M)=0$. The Heegaard Floer correction terms and the Neumann--Siebenmann invariants of $P$ and $Q$ are given by \[
    d(P)=2, \quad d(Q)=4, \quad \overline{\mu}(P)=\overline{\mu}(Q)=0;
    \]
see \cite{Saveliev-2002,Tweedy-2013}. Therefore, \eqref{eq:delta_for_m} and Theorem \ref{thm:conjugation} give \[ \begin{aligned}
    & \delta_0(P,m)=1, \quad \delta_j(P,m)=0 \quad (j\geq 1), \quad \delta_j(-P,m)=0 \quad (j\geq 0), \quad \delta_j(\pm P,c)= \pm 1 \quad (j\geq 0), \\
    & \delta_0(Q,m)=2, \quad \delta_j(Q,m)=0 \quad (j\geq 1), \quad \delta_j(-Q,m)=0 \quad (j\geq 0), \quad \delta_j(\pm Q,c)=\pm 2 \quad (j\geq 0).
\end{aligned} \]
It follows that $\delta_\infty(M,\tau)\leq 0$ and $\delta_\infty(-M,\tau)\leq 0$ by \ref{item_3}. On the other hand, we have $\delta_\infty(M,\tau)+\delta_\infty(-M,\tau)\geq 0$ by \ref{item_2}. Hence $\delta_\infty(\pm M,\tau)=0$. In particular, $\delta_R(M,\tau)=0$ by Theorem \ref{thm:main}. 

Next, let us show that $\delta_0(M,\tau)\geq 1$. As observed in \cite[Example 5.21]{Baraglia-Hekmati-2024}, we have $\ell(P)=1$ and $\ell(P\# P)\geq 2$. Thus,  \ref{item_3} and \ref{item_4} give \[
\frac{1}{2} \leq \delta_1(P\#P,m\#m) \leq \delta_0(P,m)+\delta_1(P,m)=1,
\]
and therefore $\delta_1(P\# P,m\# m)=1$ by \ref{item_1}. 

For any integral homology sphere $N$ with an odd involution $\sigma$, the equivariant connected sum $(N,\sigma) \# (-N,\sigma)$ bounds the equivariant integral homology ball $((N-\operatorname{int}B^3)\times [0,1], \sigma \times \operatorname{id})$, where $B^3$ is a small $\sigma$-invariant ball centered at a fixed point of $\sigma$. It follows that \[
    (M,\tau)\#(Q,m)\#(P,c)\#(P,c)\#(-Q,c)
\]
is equivariantly integral homology cobordant to $(P\#P,m\#m)$. Thus, \ref{item_3} and \ref{item_5} show that \begin{align*}
    1 & = \delta_1(P\# P,m\# m)=\delta_1(M\# Q\# P\#P\#(-Q), \tau \#m\#c\#c\# c) \\
    &\leq \delta_0(M,\tau)+\delta_1(Q,m)+2\delta_0(P,c)+\delta_0(-Q,c)=\delta_0(M,\tau). 
\end{align*}
Now \ref{item_5} shows that $(M,\tau)$ cannot bound an equivariant integral homology ball, completing the proof. 
\end{proof}

\appendix
\section{Proof of Theorem \texorpdfstring{\ref{thm:conjugation}}{1.4}}\label{sec:appendix}

Here we prove Theorem \ref{thm:conjugation}. We use the $\operatorname{O}(2)$-equivariant lattice spectra developed in \cite{Kang-Park-Taniguchi-2026}. In particular, we use the terminology and conventions of \cite{Kang-Park-Taniguchi-2026} (which are based on \cite{Dai-Sasahira-Stoffregen-2026}; see also \cite[Section 3]{Jo-2026}). We begin with an algebraic topology lemma.

\begin{lemma}\label{lem:Borel_equivalence}
Let $G$ be a compact Lie group, and let $f:X\to Y$ be a based $G$-map between based $G$-CW complexes. If $f$ is a based (nonequivariant) homotopy equivalence, then it induces an isomorphism \[
f^*:\widetilde{H}^*_G(Y;R) \xrightarrow{\cong} \widetilde{H}^*_G(X;R)
\]
of graded $H^*({\operatorname{B}}G;R)$-modules for every coefficient ring $R$.
\end{lemma}

\begin{proof}
By \cite[Proposition I.8.16]{tom_Dieck-1987}, the induced map \[
\bar{f}:{\operatorname{E}}G\times_G X\longrightarrow {\operatorname{E}}G\times_G Y
\]
is a fiber homotopy equivalence over ${\operatorname{B}}G$. Thus, the result follows by comparing the long exact sequences of the pairs $({\operatorname{E}}G\times_G X,{\operatorname{B}}G)$ and $({\operatorname{E}}G\times_G Y,{\operatorname{B}}G)$. 
\end{proof}

\begin{proof}[Proof of Theorem \textup{\ref{thm:conjugation}}]

Let $\Gamma$ be the standard negative-definite star-shaped plumbing associated to $Y=\Sigma(a_1,\dots,a_n)$, and let $W_\Gamma$ be the corresponding plumbing $4$-manifold. Complex conjugation $c:Y\to Y$ extends to an involution $c_\Gamma:W_\Gamma\to W_\Gamma$, and $c_\Gamma^*=-\operatorname{id}$ on $H^2(W_\Gamma;\mathbb{Z})$; see \cite[Section 4.1.1]{Baraglia-Hekmati-2024} and \cite[Section 4.9]{Kang-Park-Taniguchi-2026}.
In particular, every $\operatorname{spin}^c$ structure on
$W_\Gamma$ is Real with respect to $c_\Gamma$.

Let $\mathfrak{s}$ denote the unique $\operatorname{spin}^c$ structure on $Y$. We can choose a finite path $\gamma=(\mathfrak{t}_0,\dots,\mathfrak{t}_N)$ carrying the lattice homology of $(\Gamma,\mathfrak{s})$ \cite[Section 4.9]{Kang-Park-Taniguchi-2026}. This means that: \begin{itemize}[leftmargin=2em]
    \item Each $\mathfrak{t}_i$ is a $\operatorname{spin}^c$ structure on $W_\Gamma$ extending $\mathfrak{s}$.
    \item For each $i=0,\dots,N-1$, we have $\mathfrak{t}_{i+1}=\mathfrak{t}_i+\operatorname{PD}(v)$, for some $v\in H_2(W_\Gamma;\mathbb{Z})$ represented by a vertex of $\Gamma$.
    \item The induced map $\mathbb{H}_*(\gamma,\mathfrak{s})\to \mathbb{H}_*(\Gamma,\mathfrak{s})$ on lattice homology is an isomorphism.
\end{itemize}

For each $i=0,\dots,N$, put \[
w_i:=\frac{c_1(\mathfrak{t}_i)^2+b_2(W_\Gamma)}{4}\in 2\mathbb{Z}.
\]
Choose sufficiently large $h\in 2\mathbb{Z}$ so that \[
r_i:=\frac{w_i+h}{2} \quad (i=0,\dots,N), \quad e_i:=\min\{r_i,r_{i+1}\} \quad (i=0,\dots,N-1)
\]
are all positive integers. Define a based $S^1$-space $F$ by \[
F:= \left(\coprod_{i=0}^N S^{r_i\mathbb{C}} \amalg \coprod_{i=0}^{N-1} \left( S^{e_i\mathbb{C}}\wedge [0,1]_+\right) \right)/{\sim}, 
\]
where: \begin{itemize}[leftmargin=2em]
    \item $[0,1]_+$ denotes $[0,1]\amalg \{+\}$ with the trivial $S^1$-action and basepoint $+$.
    \item For each $i=0,\dots,N-1$, the two ends $S^{e_i\mathbb{C}}\times \{0\}$ and $S^{e_i\mathbb{C}}\times \{1\}$ of the cylinder $S^{e_i\mathbb{C}}\wedge [0,1]_+$ are attached to the spheres $S^{r_i\mathbb{C}}$ and $S^{r_{i+1}\mathbb{C}}$, respectively, via the standard inclusions. 
\end{itemize}
Let $I:F\to F$ be the involution which acts by complex conjugation on the sphere factors and fixes the interval coordinates. This makes $F$ a based $\operatorname{O}(2)=S^1\rtimes \langle I\rangle$-space; see Figure \ref{fig:lattice_spectra}. Clearly, $F$ is a space of type $\operatorname{O}(2)$-SWF at level $(0,0)$.

By \cite[Theorem 1.5]{Kang-Park-Taniguchi-2026}, there is an $\operatorname{O}(2)$-equivariant map \[
    \Sigma^{-(h/2)\mathbb{C}}F \longrightarrow \operatorname{SWF}_{\operatorname{O}(2)}(Y,\mathfrak{s},c),
\]
i.e., a morphism in $\mathfrak{C}_{\operatorname{O}(2)}$ (recall from Section \ref{subsec:categories} that $\Sigma^{-(h/2)\mathbb{C}}F \simeq_{\operatorname{O}(2),\mathrm{st}} (F,0,0,h/2)$), which is an $S^1$-stable equivalence after restricting the $\operatorname{O}(2)$-action to $S^1$. Therefore, Lemma \ref{lem:Borel_equivalence} implies that \[
\operatorname{SWFH}^*_{\operatorname{O}(2)}(Y,\mathfrak{s},c)=\widetilde{H}^*_{\operatorname{O}(2)}(\operatorname{SWF}_{\operatorname{O}(2)}(Y,\mathfrak{s},c);\mathbb{F}_2) \cong \widetilde{H}^{*+h}_{\operatorname{O}(2)}(F;\mathbb{F}_2).
\]
In particular, we have \begin{equation}\label{eq:appendix_delta_j}
    \delta_j^{\operatorname{O}(2)}(Y,c)=k_j(F)-\frac{h}{2} \quad (j\geq 0).
\end{equation}

\begin{figure}[t]
    \centering
    \begin{tikzpicture}[scale=0.8]
 \draw (-7,5) node[above]{$S^{r_0\mathbb{C}}$};
  \draw (-3,5) node[above]{$S^{r_1\mathbb{C}}$};
   \draw (3,5) node[above]{$S^{r_{N-1}\mathbb{C}}$};
    \draw (7,5) node[above]{$S^{r_N\mathbb{C}}$};
    \draw (-5,3) node[below]{\small{$S^{e_0\mathbb{C}}\wedge [0,1]_+$}};
    \draw (5,3) node[below]{\small{$S^{e_{N-1}\mathbb{C}}\wedge [0,1]_+$}};
    \draw[thick] (-3,4) circle (1);
    \draw[thick] (-7,4) circle (1);
    \draw[thick] (3,4) circle (1);
    \draw[thick] (7,4) circle (1);
    \draw (0,5) node{\textcolor{red}{$\cdots$}};
    \draw (0,3) node{\textcolor{blue}{$\cdots$}};
    \draw[thick, blue]  (-7,3)--(-1,3)  (7,3)--(1,3)  ;
    \draw[thick, red] (-7,5)--(-1,5) (7,5)--(1,5);
    \draw (-7,5) node[circle, fill, inner sep=1.2pt, black]{};
    \draw (-3,5) node[circle, fill, inner sep=1.2pt, black]{};
    \draw (3,5) node[circle, fill, inner sep=1.2pt, black]{};
    \draw (7,5) node[circle, fill, inner sep=1.2pt, black]{};
    \draw (-7,3) node[circle, fill, inner sep=1.2pt, black]{};
    \draw (-3,3) node[circle, fill, inner sep=1.2pt, black]{};
    \draw (3,3) node[circle, fill, inner sep=1.2pt, black]{};
    \draw (7,3) node[circle, fill, inner sep=1.2pt, black]{};
    \draw[thin,densely dashed] (-7,5) arc[start angle=90,end angle=270, x radius=0.35,y radius=1];
    \draw[thin] (-7,5) arc[start angle=90,end angle=-90, x radius=0.35,y radius=1];
    \draw[thin,densely dashed] (-3,5) arc[start angle=90,end angle=270, x radius=0.35,y radius=1];
    \draw[thin] (-3,5) arc[start angle=90,end angle=-90, x radius=0.35,y radius=1];
    \draw[thin,densely dashed] (3,5) arc[start angle=90,end angle=270, x radius=0.35,y radius=1];
    \draw[thin] (3,5) arc[start angle=90,end angle=-90, x radius=0.35,y radius=1];
    \draw[thin,densely dashed] (7,5) arc[start angle=90,end angle=270, x radius=0.35,y radius=1];
    \draw[thin] (7,5) arc[start angle=90,end angle=-90, x radius=0.35,y radius=1];
\end{tikzpicture}
    \caption{Schematic description of $F$. The red edge, connecting the points $\infty \in S^{r_i\mathbb{C}}$, is collapsed to a single basepoint. The blue edge, connecting the points $0\in S^{r_i\mathbb{C}}$, is pointwise fixed by the $\operatorname{O}(2)$-action.}
    \label{fig:lattice_spectra}
\end{figure}
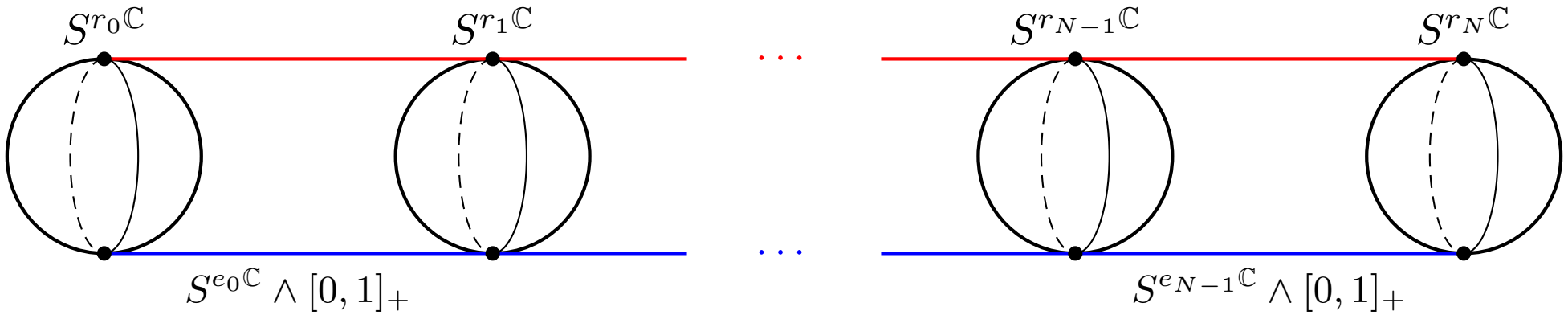

Choose $i_0\in \{0,\dots,N\}$ so that $r_{i_0}=\max_i r_i$, and let $u:S^{r_{i_0}\mathbb{C}}\hookrightarrow F$ denote the inclusion. Also, define $p:F\to S^{r_{i_0}\mathbb{C}}$ by letting: \begin{itemize}[leftmargin=2em]
    \item For each $i=0,\dots,N$, $p|_{S^{r_i\mathbb{C}}}:S^{r_i\mathbb{C}}\hookrightarrow S^{r_{i_0}\mathbb{C}}$ is the standard inclusion. 
    \item For each $i=0,\dots,N-1$, $p|_{S^{e_i\mathbb{C}}\wedge[0,1]_+}:S^{e_i\mathbb{C}}\wedge[0,1]_+\to S^{r_{i_0}\mathbb{C}}$ is given by the composition \[ 
S^{e_i\mathbb{C}}\wedge [0,1]_+\xrightarrow{\text{projection}}S^{e_i\mathbb{C}} \xrightarrow{\text{standard inclusion}} S^{r_{i_0}\mathbb{C}}.
\] 
\end{itemize}
Both $u$ and $p$ are $\operatorname{O}(2)$-equivariant. Note that $(S^{r_{i_0}\mathbb{C}})^{S^1}=\{0,\infty\}=S^0$, and that the restrictions to $S^1$-fixed-point sets, $u:(S^{r_{i_0}\mathbb{C}})^{S^1}\to F^{S^1}$ and $p:F^{S^1}\to (S^{r_{i_0}\mathbb{C}})^{S^1}$, are based $\operatorname{O}(2)$-homotopy equivalences which are homotopy inverses to each other. Recall the ideal $J_F\subset \mathbb{F}_2[w_1,w_2]$ from Section \ref{subsec:type_SWF}. We have a commutative diagram \[
\begin{tikzcd}
    \widetilde{H}^*_{\operatorname{O}(2)}(F;\mathbb{F}_2) \ar[d, "u^*"] \ar[r] & \mathbb{F}_2[w_1,w_2]=\widetilde{H}^*_{\operatorname{O}(2)}(F^{S^1};\mathbb{F}_2) \ar[d, "\cong"', "u^*"] \\
    \widetilde{H}^*_{\operatorname{O}(2)}(S^{r_{i_0}\mathbb{C}};\mathbb{F}_2) \ar[r] & \mathbb{F}_2[w_1,w_2]=\widetilde{H}^*_{\operatorname{O}(2)}((S^{r_{i_0}\mathbb{C}})^{S^1};\mathbb{F}_2),
\end{tikzcd}
\]
where the images of the upper and lower horizontal maps are $J_F$ and $J_{S^{r_{i_0}\mathbb{C}}}$, respectively. The diagram shows that $J_F\subset J_{S^{r_{i_0}\mathbb{C}}}$, while considering $p^*$ instead of $u^*$ gives $J_{S^{r_{i_0}\mathbb{C}}}\subset J_F$, and hence $J_F=J_{S^{r_{i_0}\mathbb{C}}}$. On the other hand, the equivariant Thom isomorphism implies that the lower horizontal map is multiplication by $w_2^{r_{i_0}}$. Hence $J_F=(w_2^{r_{i_0}})$. By the definition of $k_j$, we have $k_j(F)=r_{i_0}$ for every $j\geq 0$. Thus, \eqref{eq:appendix_delta_j} gives \[
\delta_j^{\operatorname{O}(2)}(Y,c) = r_{i_0}-\frac{h}{2}=\max _{0\leq i\leq N} r_i-\frac{h}{2} \quad (j\geq 0).
\]
Since $\gamma$ carries the lattice homology of $(\Gamma,\mathfrak{s})$, $\max_i w_i$ is the highest grading of the associated graded root. Hence \cite[Section 7.1, equation (7.3)]{Dai-Sasahira-Stoffregen-2026} gives \[
d(Y)=\max_{0\leq i\leq N} w_i=2\max_{0\leq i\leq N} r_i -h.
\]
This proves that $\delta_j^{\operatorname{O}(2)}(Y,c)=d(Y)/2$ for every $j\geq 0$.

Finally, regard $W_\Gamma$ as a cobordism from $-Y$ to $\varnothing$, equipped with the Real $\operatorname{spin}^c$ structure $\mathfrak{t}_{i_0}$. Applying \cite[Theorem 3.17(2)]{Baraglia-Hekmati-2024} gives \[
\delta_j^{\operatorname{O}(2)}(-Y,c) \leq -\frac{c_1(\mathfrak{t}_{i_0})^2+b_2(W_\Gamma)}{8}=-\frac{w_{i_0}}{2}=-\frac{d(Y)}2 \quad (j\geq 0).
\]
On the other hand, property \ref{item_2} (in Section \ref{sec:example}) gives \[
\delta_j^{\operatorname{O}(2)}(-Y,c) \geq -\delta_j^{\operatorname{O}(2)}(Y,c) =-\frac{d(Y)}2 \quad (j\geq 0).
\]
Consequently, we have $\delta_j^{\operatorname{O}(2)}(-Y,c)=-d(Y)/2$ for every $j\geq 0$.
\end{proof}

\bibliography{references}{}
\bibliographystyle{alpha}
\end{document}